\documentclass[11pt,twoside]{article}
\usepackage[hmargin=3cm,vmargin=1in,a4paper,centering]{geometry}
\usepackage[T1]{fontenc}
\usepackage{lmodern}
\usepackage[lining]{ebgaramond}
\usepackage{amsmath,amsthm,mathtools}
\usepackage[dvipsnames]{xcolor}
\usepackage[ebgaramond]{newtxmath}
\numberwithin{equation}{section}
\usepackage{mleftright}
\mleftright
\usepackage[nobottomtitles]{titlesec}
\titleformat{\section}{\normalfont\large\bfseries}{\filcenter\S\thesection.}{1ex}{\filcenter}
\titleformat{\subsection}{\normalfont\bfseries}{\filcenter\S\thesubsection.}{1ex}{\filcenter}
\usepackage[colorlinks,allcolors=blue,pagebackref]{hyperref}
\usepackage{pifont}
\renewcommand*{\backrefalt}[4]{%
\ifcase #1 %
\textcolor{red}{No citations}%
\or
\ding{43}~p.~#2%
\else
\ding{43}~pp.~#2%
\fi}
\usepackage{breakcites}
\allowdisplaybreaks
\ifdefined\iflatexml
\theoremstyle{plain}
\newtheorem{theorem}{Theorem}[section]
\newtheorem{proposition}[theorem]{Proposition}
\newtheorem{lemma}[theorem]{Lemma}

\newtheorem{conjecture}[theorem]{Conjecture}
\theoremstyle{definition}
\newtheorem{remark}[theorem]{Remark}
\else
\usepackage{tcolorbox,varwidth}
\tcbuselibrary{skins, breakable, theorems}
\colorlet{thmcolor}{orange!80!white}
\colorlet{remcolor}{teal!50!white}
\usepackage{keytheorems}
\tcbset{commonstyle/.style={%
colback=white!95!tcbcolframe,
colbacktitle=white!80!tcbcolframe,
arc=2mm,
fonttitle=\bfseries,
coltitle=black,
enhanced,
varwidth boxed title*=-2cm,
attach boxed title to top left={yshift=-3mm,xshift=0.5cm,yshifttext=-1mm},
description font=\mdseries,
breakable,
before upper={\parindent15pt\noindent},
beforeafter skip balanced=10.0pt plus 1.0pt minus 1.0pt,
separator sign={\textbf{: }},
overlay first={\draw[color=tcbcolframe, line width=.5pt] (frame.south west)--(frame.south east);},
overlay middle={\draw[color=tcbcolframe, line width=.5pt] (frame.south west)--(frame.south east);\draw[color=tcbcolframe, line width=.5pt] (frame.north west)--(frame.north east);},
overlay last={\draw[color=tcbcolframe, line width=.5pt] (frame.north west)--(frame.north east);}
}
}
\newkeytheoremstyle{mythmstyle}{
bodyfont=\normalfont,
headpunct={},
notebraces={}{},
noteseparator={: },
notefont=\bfseries,
tcolorbox = {colframe=thmcolor,commonstyle}
}
\newkeytheoremstyle{myremstyle}{
bodyfont=\normalfont,
headpunct={},
notebraces={}{},
noteseparator={: },
notefont=\bfseries,
tcolorbox = {colframe=remcolor,commonstyle}
}
\newkeytheorem{theorem}[
name=Theorem,
style=mythmstyle,
parent=section
]
\newkeytheorem{lemma}[
name=Lemma,
style=mythmstyle,
sibling=theorem
]
\newkeytheorem{proposition}[
name=Proposition,
style=mythmstyle,
sibling=theorem
]
\newkeytheorem{corollary}[
name=Corollary,
style=mythmstyle,
sibling=theorem
]
\newkeytheorem{remark}[
name=Remark,
sibling=theorem,
style=myremstyle
]
\newkeytheorem{conjecture}[name=Conjecture,style=mythmstyle,sibling=theorem]
\fi
\usepackage{microtype,enumitem,booktabs,graphicx,tikz,needspace}
\newcommand{\dr}{\mathrm{d}}
\newcommand{\er}{\mathrm{e}}
\newcommand{\ir}{\mathrm{i}}
\newcommand{\cl}{\mathrm{cl}}

\newcommand{\asize}{\footnotesize}
\newcommand{\twoauth}[2]{\makebox[0.4\textwidth]{#1}\makebox[0.4\textwidth]{#2}}
\title{Sharp upper bounds for Robin eigenvalues}
\author{%
Michael Levitin\\
\asize Department of Mathematics and Statistics,  University of Reading\\%
\asize Pepper Lane, Whiteknights, Reading RG6 6AX, U. K.\\%
\asize \href{mailto:M.Levitin@reading.ac.uk}{\nolinkurl{M.Levitin@reading.ac.uk}}\\%
\asize \url{https://www.michaellevitin.net}\\%
\asize ORCID: 0000-0003-0020-3265
\and
\twoauth{Iosif Polterovich}{Denis Vinokurov}\\%
\asize D\'e\-par\-te\-ment de math\'ematiques et de statistique, Univer\-sit\'e de Mont\-r\'eal\\%
\asize CP 6128 succ Centre-Ville, Mont\-r\'eal QC  H3C 3J7, Canada\\%
\twoauth{\asize\href{mailto:iosif.polterovich@umontreal.ca}{\nolinkurl{iosif.polterovich@umontreal.ca}}}%
{\asize\href{mailto:denis.vinokurov@umontreal.ca}{\nolinkurl{denis.vinokurov@umontreal.ca}}}\\%
\twoauth{\asize\url{https://www.dms.umontreal.ca/\~iossif}}{\asize\url{https://denis-vinokurov.com}}\\%
\twoauth{\asize ORCID: 0009-0007-0052-6589}{\asize ORCID: 0000-0001-6045-319X}%
}
\date{\small 18 December 2026}

\newcommand{\mydoi}[1]{\href{https://doi.org/#1}{doi: #1}}
\newcommand{\myarXiv}[1]{\href{https://arxiv.org/abs/#1}{arXiv: #1}}

\begin{document}
\maketitle
\begin{abstract}
We establish sharp scale-invariant upper bounds for Robin eigenvalues of Euclidean domains in terms of their volume and boundary measure, for arbitrary real values of the Robin parameter. The optimal constants coincide with those for the Steklov and weighted Neumann problems. For simply connected planar domains, we obtain stronger bounds for low Robin eigenvalues and prove their sharpness. We also propose a Robin analogue of  P\'olya's  conjecture.
\end{abstract}

\begin{center}
{\footnotesize\noindent
}
\end{center}

{\footnotesize\tableofcontents}

\section{Introduction and main results}\label{sec:intro}

\subsection{The maximisation problem}\label{sec:intro-planar}

How large can a Robin eigenvalue be on a planar domain of given area and
perimeter? Let $\lambda_k(\Omega,\beta)$, $\beta\in\mathbb{R}$, denote the Robin eigenvalues,
numbered from $k=0$, of the Laplacian with boundary condition $\partial_n u+\beta u=0$.
Our main result in the plane is the sharp inequality
\begin{equation}\label{eq:bound2d}
|\Omega|\lambda_k(\Omega,\beta)-\beta|\partial\Omega|\le 8\pi k.
\end{equation}
The constant on the right-hand side has a familiar interpretation. By~\cite{GKL}, it is the supremum of the
$k$th perimeter-normalised Steklov eigenvalue over all bounded Lipschitz
planar domains. It is also the supremum of the $k$th area-normalised
Laplace eigenvalue over all Riemannian metrics on the two-sphere
\cite{Sphere}.

One direction of this connection with the Steklov problem is immediate.
Indeed, if $\sigma_k(\Omega)$ is the $k$th Steklov eigenvalue, then
\[
\lambda_k(\Omega,-\sigma_k(\Omega))=0.
\]
Thus the expression on the left-hand side of \eqref{eq:bound2d} reduces to
$|\partial\Omega|\sigma_k(\Omega)$ for this choice of $\beta$.
Our result shows that allowing $\beta$ to vary freely does not increase
the supremum. One obtains the same supremum even
if one considers only \emph{positive} Robin parameters.

The equality of the Robin and Steklov suprema persists in every
dimension $d\ge2$. To state the
result, let $\Omega\subset\mathbb R^d$ be a bounded Lipschitz domain,
by which we mean a connected open set with Lipschitz boundary.
We write $|\Omega|$ for its volume, $|\partial\Omega|$ for its boundary
measure and $\dr s$ for the surface element. For $\beta\in\mathbb R$, we consider the Robin problem
\begin{equation}\label{eq:robin}
-\Delta u=\lambda u\quad\text{in }\Omega,\qquad
\partial_n u+\beta u=0\quad\text{on }\partial\Omega,
\end{equation}
where $\partial_n$ is the exterior normal derivative. The problem is understood
in the weak sense, via the quadratic form
\[
q_\beta[u]=\int_\Omega|\nabla u|^2\,\dr x+\beta\int_{\partial\Omega}|u|^2\,\dr s,
\qquad u\in H^1(\Omega),
\]
which is closed and bounded below for every real $\beta$. The spectrum
of~\eqref{eq:robin} is discrete, and we denote the eigenvalues, counted with
multiplicity, by
\[
\lambda_0(\Omega,\beta)<\lambda_1(\Omega,\beta)\le\lambda_2(\Omega,\beta)\le\cdots.
\]
They are increasing in $\beta$. The spectrum is nonnegative when $\beta\ge0$,
whereas for $\beta<0$ there are finitely many negative eigenvalues. The Neumann
problem is the particular case $\beta=0$, and we write
\[
\mu_k(\Omega):=\lambda_k(\Omega,0),\qquad k\ge0.
\]

For fixed $\beta$, prescribing the volume and boundary measure fixes the
Rayleigh quotient of the constant function,
$\beta|\partial\Omega|/|\Omega|$. We seek the least constant $A_{d,k}$
such that
\[
\lambda_k(\Omega,\beta)\le
\beta\frac{|\partial\Omega|}{|\Omega|}+\frac{A_{d,k}}{|\Omega|^{2/d}}
\]
uniformly in the geometric data and in $\beta$. Thus we ask how far an eigenvalue can lie above the
Rayleigh quotient of the constant function.

Since $\lambda_k(t\Omega,\beta/t)=t^{-2}\lambda_k(\Omega,\beta)$, it is
convenient to use the normalisation which, in the plane, goes back
to~\cite{FreitasLaugesenSzego}:
\begin{equation}\label{eq:betan}
\beta_\Omega:=\alpha\frac{|\Omega|^{(d-2)/d}}{|\partial\Omega|},\qquad \alpha\in\mathbb{R}.
\end{equation}
Then $\beta_{t\Omega}=\beta_\Omega/t$, and the scale-invariant quantity to be maximised is
\[
|\Omega|^{2/d}\lambda_k(\Omega,\beta_\Omega)-\alpha.
\]
For $k=0$, testing with the constant function gives
\begin{equation}\label{eq:ground}
\lambda_0(\Omega,\beta_\Omega)|\Omega|^{2/d}\le\alpha
\qquad\text{for all }\alpha\in\mathbb{R}.
\end{equation}
In the plane, increasingly elongated rectangles approach equality for
each fixed $\alpha$~\cite[Theorem~A]{FreitasLaugesenSzego}. For higher eigenvalues, we shall be
concerned with the best bound uniform in $\alpha$, rather than with the
maximisation of an individual Robin eigenvalue for a fixed $\alpha$.

\subsection{Robin, weighted Neumann and Steklov eigenvalues}\label{sec:intro-main}

The optimal constant $A_{d,k}$ can be found by varying the mass
distribution in a Neumann problem. For a compact set $X$, let
$\mathcal M^c(X)$ denote the space of signed nonatomic (i.e., continuous)
Radon measures on $X$, and set
$\mathcal M_+^c(X):=\{\eta\in\mathcal M^c(X):\eta\ge0\}$.

For $0\ne\eta\in\mathcal M_+^c(\overline\Omega)$, let
$\mu_k(\Omega,\eta)$ denote the weighted Neumann eigenvalues, defined
by the min--max principle for the Rayleigh quotient
$\int_\Omega|\nabla u|^2\,\dr x\big/\int_{\overline\Omega}|u|^2\,\dr\eta$;
see~\eqref{eq:weighted-var}. Weighted eigenvalues were studied in the more general setting
of energy forms~\cite{GNY}.
In dimension two, the maximisation of weighted Laplace eigenvalues
is closely related to eigenvalue optimisation in a conformal class;
see, for instance,~\cite{Kok,KSMinMax}.
The corresponding optimisation problem on closed manifolds in
higher dimensions was studied in~\cite{KSHigher,VinMax}.
In the context of Neumann shape optimisation, a different weighted problem
was considered in~\cite{BucurHenrot,BucurMartinetOudet}, with the same
density entering both the numerator and the denominator of the Rayleigh quotient.
Following~\cite{VinSteklov}, we set
\begin{equation}\label{eq:weighted-sup}
\mathcal{W}_{d,k}:=\sup_\Omega |\Omega|^{(2-d)/d}\Lambda_k^{\mathrm N}(\Omega),
\qquad
\Lambda_k^{\mathrm N}(\Omega):=\sup_{0\ne\eta\in\mathcal M_+^c(\overline\Omega)}
\mu_k(\Omega,\eta)\eta(\overline\Omega),
\end{equation}
where the first supremum is over bounded Lipschitz domains in $\mathbb{R}^d$.
By~\cite[Corollary~1.9]{Vin} and~\cite{GKL}, the
supremum defining $\Lambda_k^{\mathrm N}(\Omega)$ is unchanged if restricted
to smooth strictly positive densities on $\overline\Omega$.
For $k\ge1$, there is no maximising measure in dimension two,
whereas one always exists in dimensions $d\ge3$; see~\cite[Corollaries~1.9 and~1.13]{Vin}.
Any maximising measure is proportional to the energy density
of a sphere-valued harmonic map~\cite[Theorem~1.1]{Vin}.
The constant $\mathcal W_{d,k}$ is finite and grows at most as
$k^{2/d}$ for fixed $d$ by~\cite[Remark~5.10]{GNY}; for the corresponding
bounds on Steklov eigenvalues, see~\cite{ColboisElSoufiGirouard}.

The choice $\eta=\dr s$ gives the Steklov problem. Restricting the measure
in this way leaves the supremum over domains unchanged. More precisely,
\begin{equation}\label{eq:steklov-sup}
\mathcal W_{d,k}=\sup_\Omega
|\Omega|^{(2-d)/d}|\partial\Omega|\sigma_k(\Omega).
\end{equation}
Indeed, one can approximate a prescribed smooth mass distribution in
the interior by the boundary measures of small holes, suitably normalised.
The associated Steklov eigenvalues then approximate the weighted Neumann
eigenvalues with the same normalisation. This is the content of the
homogenisation theorem~\cite[Theorem~1.11]{GKL}, which follows the
earlier work~\cite{GLhom}. This approach was used in~\cite{GKL}
and subsequently in~\cite{VinSteklov} to obtain sharp geometric
bounds for Steklov eigenvalues.
We give the details in \S\ref{sec:sharp-weighted}.

In dimension two, the passage from weighted Neumann to Laplace eigenvalues
has a simple geometric explanation. Identify the plane with the punctured
sphere by stereographic projection. Extend a smooth positive density
$\rho\,\dr x$ on $\Omega$ by zero to the sphere. Restricting trial functions
to $\Omega$ preserves their weighted mass and can only decrease their
Dirichlet energy, which is conformally invariant. Hence the normalised
weighted Neumann eigenvalue is bounded above by the corresponding
normalised eigenvalue on the sphere with the extended density. Approximating
this density in $L^p$, $p>1$, by smooth positive densities amounts to
approximating the latter problem by Laplace eigenvalue problems for
smooth conformal metrics~\cite{GKL}. Combining the sharp bound on the sphere~\cite{Sphere}
with the lower bound for the conformal spectrum
(see~\cite{ColboisElSoufiConformal} and~\cite[Remark~1.12]{Vin}), we obtain
$\Lambda_k^{\mathrm N}(\Omega)=\mathcal W_{2,k}=8\pi k$
for every bounded Lipschitz planar domain $\Omega$.

Our first theorem identifies $A_{d,k}$ with $\mathcal W_{d,k}$.
\begin{theorem}\label{thm:robin}
Let $d\ge2$, let $\Omega\subset\mathbb{R}^d$ be a bounded Lipschitz domain,
and let $\beta_\Omega$ be given by~\eqref{eq:betan}. For every $k\ge0$
and $\alpha\in\mathbb{R}$,
\begin{equation}\label{eq:general-d}
|\Omega|^{2/d}\lambda_k(\Omega,\beta_\Omega)\le\mathcal{W}_{d,k}+\alpha.
\end{equation}
In particular, in dimension two,
\begin{equation}\label{eq:general}
|\Omega|\lambda_k(\Omega,\alpha/|\partial\Omega|)\le8\pi k+\alpha.
\end{equation}
The bounds are sharp for either sign of the Robin parameter; see~\eqref{eq:sharp}.
\end{theorem}

The proof rests on a variational observation. For
$\lambda=\lambda_k(\Omega,\beta)$, the form
\[
q_\beta[u]-\lambda\int_\Omega |u|^2\,\dr x
=\int_\Omega|\nabla u|^2\,\dr x
-\int_{\overline\Omega}|u|^2\,\dr\eta,\qquad
\eta=\lambda\,\dr x-\beta\,\dr s,
\]
has at most $k$ negative directions. The quantity we wish to bound is
precisely the total mass of $\eta$, up to a volume factor. If $\eta$
is nonnegative, the required estimate follows at once from
\eqref{eq:weighted-sup}. The main difficulty is that $\eta$ may change
sign. In \S\ref{sec:sharp}, we simplify and extend the argument
of~\cite{GNS} to show that allowing signed nonatomic measures
under the same index constraint does not increase the optimal mass.
This argument also allows us to replace $\beta\,\dr s$ by a boundary
measure of variable sign.

For $\nu\in\mathcal M^c(\partial\Omega)$, define the Robin variational
eigenvalues by
\begin{equation}\label{eq:radon-var}
\lambda_k(\Omega,\nu):=
\inf_{\substack{V\subset C^\infty(\overline\Omega)\\\dim V=k+1}}
\sup_{u\in V\setminus\{0\}}
\frac{\displaystyle\int_\Omega|\nabla u|^2\,\dr x+
\int_{\partial\Omega}|u|^2\,\dr\nu}
{\displaystyle\int_\Omega|u|^2\,\dr x},
\end{equation}
where $C^\infty(\overline\Omega)$ consists of restrictions to
$\overline\Omega$ of functions smooth in a neighbourhood of
$\overline\Omega$. In general,
$\lambda_k(\Omega,\nu)\in\mathbb R\cup\{-\infty\}$. For
$\nu=\beta\,\dr s$ we recover $\lambda_k(\Omega,\beta)$.
For the relation to the usual Sobolev-space formulation, see
\S\ref{sec:sharp-measures}.

\begin{theorem}\label{thm:general}
Let $d\ge2$ and let $\Omega\subset\mathbb{R}^d$ be a bounded Lipschitz domain.
For every $\nu\in\mathcal M^c(\partial\Omega)$ and every $k\ge0$,
\begin{equation}\label{eq:measure-bound}
|\Omega|\lambda_k(\Omega,\nu)\le
\mathcal{W}_{d,k}|\Omega|^{(d-2)/d}+\nu(\partial\Omega).
\end{equation}
The bounds are sharp when the domain and the Robin parameter are allowed to vary, even if the sign of the parameter is prescribed:
\begin{equation}\label{eq:sharp}
\begin{split}
&\sup_{\Omega,\,\beta>0}|\Omega|^{(2-d)/d}
\left(|\Omega|\lambda_k(\Omega,\beta)-\beta|\partial\Omega|\right)\\
&=\sup_{\Omega,\,\beta<0}|\Omega|^{(2-d)/d}
\left(|\Omega|\lambda_k(\Omega,\beta)-\beta|\partial\Omega|\right)
=\mathcal{W}_{d,k},
\end{split}
\end{equation}
where the suprema are over bounded smooth domains in $\mathbb{R}^d$.
\end{theorem}
For $k=0$, sharpness follows by letting $\beta$ tend to zero from either
side. Indeed, analytic perturbation theory~\cite{Kato} gives
\[
\lambda_0(\Omega,\beta_\Omega)|\Omega|^{2/d}
=\alpha-c_\Omega\alpha^2+O(\alpha^3)\quad\text{as }\alpha\to0,
\quad
c_\Omega=\frac{|\Omega|^{(d-2)/d}}{|\partial\Omega|^{2}}\int_\Omega|\nabla w|^2\,\dr x>0,
\]
where $w$ is a solution of $-\Delta w=|\partial\Omega|/|\Omega|$ in $\Omega$,
$\partial_n w=-1$ on $\partial\Omega$.

Taking $\dr\nu=\beta_\Omega\,\dr s$ in
Theorem~\ref{thm:general} and recalling that
$\mathcal W_{2,k}=8\pi k$, we obtain Theorem~\ref{thm:robin}.
The proofs are given in \S\ref{sec:sharp}.

For $k\ge1$, sharpness for negative parameters follows by taking
$\beta=-\sigma_k(\Omega)$ in \eqref{eq:sharp} and using
\eqref{eq:steklov-sup}. For positive parameters, we use homogenisation
a second time, now for the Robin problem. The idea is to start with a
nearly optimal smooth Neumann weight $V$, rescaled so that the $k$-th
Neumann eigenvalue of $-\Delta-V$ is zero. Adding a constant $C>\max V$
makes the potential positive and shifts this eigenvalue to $C$. Since
\[
C|\Omega|-\int_\Omega(C-V)\,\dr x=\int_\Omega V\,\dr x,
\]
the shift disappears from the quantity being maximised. The homogenisation theorem of~\cite{Lo} allows us to realise $C-V$ in the limit by imposing a
constant positive Robin parameter on the boundaries of small holes.
The contribution of the outer boundary vanishes as the parameter tends
to zero.

\begin{remark}\label{rem:atoms}
In fact, the bound~\eqref{eq:measure-bound} remains valid for boundary measures
$\nu = \nu_{+} - \nu_{-}$ when $\nu_{+}$ is arbitrary (i.e., possibly with atoms); see
\S\ref{sec:sharp-upper}. However, $\nu_{-}$ must be nonatomic. Indeed, for $\nu=-a\delta_x$, where
$x\in\partial\Omega$ and $a>0$, the Robin form is nonnegative on the
codimension-one subspace of functions vanishing at $x$. Hence
$\lambda_1(\Omega,\nu)\ge0$, whereas the right-hand side
of~\eqref{eq:measure-bound} tends to $-\infty$ as $a\to+\infty$.
\end{remark}

\begin{remark}\label{rem:explicit-constants}
Apart from $\mathcal{W}_{2,k}=8\pi k$, the exact values of some of the
constants in~\eqref{eq:general-d} are known. By
\cite[Theorems~1.5 and~1.7]{VinSteklov} and
\cite[Theorem~1.1]{CLY},
\begin{equation}\label{eq:explicit-constants}
\begin{aligned}
\mathcal{W}_{d,k}&=\frac{d(d-1)}{d-2}(k\omega_d)^{2/d},
&&d\ge7,\quad k=1,2,\\
\mathcal{W}_{d,1}&=\frac{d(d-1)}{d-2}\omega_d^{2/d}\sin^2\vartheta_d,
&&3\le d\le6,
\end{aligned}
\end{equation}
where $\vartheta_d$ is the value of the regular rotationally symmetric
harmonic-map profile at its first stationary radius, that is, $f(1)$ for
the solution of
\[
f''+\frac{d-1}{r}f'-\frac{d-1}{r^2}\sin f\cos f=0,\qquad
f(0)=0,\quad f'>0\text{ on }(0,1),\quad f'(1)=0.
\]
Thus~\eqref{eq:general-d} gives explicit sharp
bounds for the Robin eigenvalue of index one in every dimension
and for that of index two in dimensions $d\ge7$.
\end{remark}

\subsection{Simply connected planar domains}

The homogenisation argument described above to prove sharpness raises a natural question.
How much does the optimal constant decrease if we require a planar
domain to be simply connected? For the Steklov problem, the answer is
known for every $k$. The sharp constant drops from $8\pi k$ to $2\pi k$
by the Hersch--Payne--Schiffer inequality~\cite{HerschPayneSchiffer}
and its sharpness~\cite{GirouardPolterovich}. For $k\ge2$, this Steklov bound is
strict~\cite[Theorem~1.8]{VinSteklov}. For the Robin problem,
we determine the corresponding constants for $k=1,2$. They lie strictly
between $2\pi k$ and $4\pi k$.

Let $\mathbb{D}$ be the unit disk, let $j_{0,1}$ denote the first
positive zero of the Bessel function $J_0$, and set
\[
\mathcal{J}:=\pi\left(j_{0,1}^2-2\right)\approx11.885<4\pi.
\]

\begin{theorem}\label{thm:low}
Let $\Omega\subset\mathbb{R}^2$ be a bounded simply connected Lipschitz
domain. For every $\alpha\in\mathbb{R}$ and $k=1,2$,
\begin{equation}\label{eq:low}
|\Omega|\lambda_k\left(\Omega,\frac{\alpha}{|\partial\Omega|}\right)
\le k\mathcal{J}+\alpha.
\end{equation}
The constant $k\mathcal{J}$ is optimal. For $k=1$, equality holds for the
disk at $\alpha=2\pi$; for $k=2$, the bound is approached at $\alpha=4\pi$
by simply connected domains degenerating to two equal disks.
\end{theorem}

\begin{remark}\label{rem:earlier-robin}
The geometry of the extremal domains is familiar from earlier work
on maximising individual Robin eigenvalues at fixed $\alpha$. Write
\[
F(t):=\pi\lambda_1\left(\mathbb{D},\frac{t}{2\pi}\right).
\]
It was proved in~\cite[Theorem~B]{FreitasLaugesenSzego} that
\[
|\Omega|\lambda_1\left(\Omega,\frac{\alpha}{|\partial\Omega|}\right)
\le F(\alpha),\qquad -2\pi\le\alpha\le2\pi,
\]
for every bounded simply connected Lipschitz planar domain $\Omega$.
The corresponding two-disk bound
\[
|\Omega|\lambda_2\left(\Omega,\frac{\alpha}{|\partial\Omega|}\right)
<2F(\alpha/2)
\]
was proved in~\cite{GirouardLaugesen} for
$-4\pi\le\alpha\le0$ and in~\cite{KimLaugesen} for
$0<\alpha\le4\pi$. Both comparisons are sharp at each parameter in the
indicated ranges. For a ball comparison in higher dimensions with a
fixed negative Robin parameter, see~\cite{FreitasLaugesenWeinberger}.

\end{remark}

What singles out the endpoints $2\pi$ and $4\pi$ in
Theorem~\ref{thm:low}? The function $F(t)-t$ attains its maximum
$\mathcal J$ at $t=2\pi$. The corresponding Robin parameter on the unit
disk is one. In the conformal transplantation argument of
\S\ref{sec:low}, whenever the eigenvalue under consideration is nonnegative, we use the radial profile of the corresponding disk eigenfunction independently of $\alpha$.
This gives a single affine
bound on the whole real line, agreeing with the sharp disk and two-disk
comparisons at their respective right endpoints.

\subsection{Robin--Steklov duality}\label{sec:intro-dtn}

The identity $\lambda_k(\Omega,-\sigma_k(\Omega))=0$ used above
is the zero-energy case of a more general correspondence. It gives
a useful interpretation of Theorem~\ref{thm:robin} as a sharp bound
for a family of Dirichlet-to-Neumann operators.

The eigenvalue counting function of~\eqref{eq:robin} is
\[
\mathcal{N}_\Omega(\Lambda;\beta)
:=\#\{k\in\mathbb{N}_0:\lambda_k(\Omega,\beta)\le\Lambda\},\qquad\Lambda\in\mathbb{R},
\]
where $\mathbb{N}_0:=\mathbb{N}\cup\{0\}$; negative eigenvalues are included.
In the Neumann case we write
$\mathcal{N}^{\mathrm N}_\Omega(\Lambda):=\mathcal{N}_\Omega(\Lambda;0)$, and we denote by
$\mathcal{N}^{\mathrm D}_\Omega(\Lambda)$ the counting function of the Dirichlet Laplacian in $\Omega$.

Let
$\lambda^{\mathrm D}_0(\Omega)<\lambda^{\mathrm D}_1(\Omega)\le\cdots$ be the
eigenvalues of the Dirichlet Laplacian in $\Omega$, and let
$\operatorname{spec}^{\mathrm D}(\Omega)$ be the set of these eigenvalues.
For $\Lambda\in\mathbb{R}\setminus\operatorname{spec}^{\mathrm D}(\Omega)$,
the Dirichlet-to-Neumann map $\mathcal D_\Lambda$ sends a function $f$ on
$\partial\Omega$ to $\partial_n u$, where $u$ is the solution of
$-\Delta u=\Lambda u$ in $\Omega$ with $u=f$ on $\partial\Omega$; it is a
self-adjoint operator in $L^2(\partial\Omega)$ which is bounded below and
has compact resolvent~\cite{ArendtMazzeo}. A number $\sigma$ is an
eigenvalue of $\mathcal D_\Lambda$ of multiplicity $m$ if and only if
$\Lambda$ is an eigenvalue of the Robin problem~\eqref{eq:robin} with
$\beta=-\sigma$, of the same multiplicity; this duality goes back
to~\cite{Friedlander}.

For every $k\ge0$, the function $\beta\mapsto\lambda_k(\Omega,\beta)$ is
continuous and strictly increasing on $\mathbb{R}$ (strictly, since by
unique continuation a Robin eigenfunction cannot vanish identically on
$\partial\Omega$); it tends to $-\infty$ as $\beta\to-\infty$ and to
$\lambda^{\mathrm D}_k(\Omega)$ as $\beta\to+\infty$. Therefore, the
eigenvalues $\sigma_0(\Lambda)\le\sigma_1(\Lambda)\le\cdots$ of
$\mathcal D_\Lambda$, repeated according to multiplicity, are uniquely
determined by
\[
\lambda_{j+\mathcal{N}^{\mathrm D}_\Omega(\Lambda)}
\left(\Omega,-\sigma_j(\Lambda)\right)=\Lambda,\qquad j\ge0,
\]
whereas the Robin eigenvalues of indices less than
$\mathcal{N}^{\mathrm D}_\Omega(\Lambda)$ are less than $\Lambda$ for all
$\beta$. In particular, $\sigma_j(0)=\sigma_j(\Omega)$ are the Steklov
eigenvalues. It follows that
\[
\mathcal{N}_\Omega(\Lambda;\beta)
=\mathcal{N}^{\mathrm D}_\Omega(\Lambda)
+\#\{j\in\mathbb{N}_0:\sigma_j(\Lambda)\le-\beta\}
\qquad\text{for all }\beta\in\mathbb{R},
\]
which, for $\beta=0$, is the identity of~\cite{Friedlander}, and that, for
$k\ge0$ and $a\in\mathbb{R}$, the inequality
$|\Omega|\lambda_k(\Omega,\beta)\le a+\beta|\partial\Omega|$ holds for all
$\beta\in\mathbb{R}$ if and only if
\[
|\Omega|\Lambda+|\partial\Omega|\sigma_j(\Lambda)\le a
\]
for all
$\Lambda\in\mathbb{R}\setminus\operatorname{spec}^{\mathrm D}(\Omega)$ and
$j\ge0$ such that $j+\mathcal{N}^{\mathrm D}_\Omega(\Lambda)=k$.

Thus, Theorem~\ref{thm:robin} is equivalent to the bounds
\begin{equation}\label{eq:dtn-thm}
|\Omega|\Lambda+|\partial\Omega|\sigma_j(\Lambda)
\le\mathcal{W}_{d,\,j+\mathcal{N}^{\mathrm D}_\Omega(\Lambda)}|\Omega|^{(d-2)/d}
\end{equation}
for every bounded Lipschitz domain $\Omega\subset\mathbb{R}^d$, every
$\Lambda\in\mathbb{R}\setminus\operatorname{spec}^{\mathrm D}(\Omega)$ and
every $j\ge0$; in dimension two the right-hand side is
$8\pi\left(j+\mathcal{N}^{\mathrm D}_\Omega(\Lambda)\right)$.
Bounds of this form for positive energies, with a non-sharp
constant, were studied in the Riemannian setting in \cite[\S~4.2]{Medvedev}. See also the survey~\cite[\S~4.4]{GLP}, where these bounds are discussed in the planar setting and the question of their extension to higher dimensions is raised. Inequality~\eqref{eq:dtn-thm} provides such an extension with the optimal constant. 

For bounded
simply connected planar Lipschitz domains, Theorem~\ref{thm:low} states
that the left-hand side of~\eqref{eq:dtn-thm} does not exceed
$\mathcal{J}\left(j+\mathcal{N}^{\mathrm D}_\Omega(\Lambda)\right)$ whenever
$j+\mathcal{N}^{\mathrm D}_\Omega(\Lambda)\in\{1,2\}$. Moreover,
by~\eqref{eq:low-neg}, for such domains
\[
|\Omega|\Lambda+|\partial\Omega|\sigma_j(\Lambda)\le2\pi j,
\qquad j=1,2,\quad\Lambda\le0,
\]
which extends the Hersch--Payne--Schiffer
inequality~\cite{HerschPayneSchiffer} for these indices from $\Lambda=0$ to all
nonpositive energies. For $\Lambda>0$, Theorem~\ref{thm:low} improves the bound
\[
|\Omega|\Lambda+|\partial\Omega|\sigma_1(\Lambda)\le4\pi,
\qquad 0<\Lambda<\lambda_0^{\mathrm D}(\Omega),
\]
which follows from \cite[Theorem~A]{LimaMenezes}.


At $\Lambda=0$, \eqref{eq:dtn-thm} is precisely the Steklov bound
with the optimal constant given by~\eqref{eq:steklov-sup}. Thus the optimal constant at zero energy
continues to work at every energy, provided one counts the Dirichlet
eigenvalues below $\Lambda$ in the index. For $\Lambda<0$, no adjustment
of the index is needed.

\subsection{Riesz means and explicit bounds}

The sharp constants $\mathcal W_{d,k}$ are known only in a few cases
when $d\ge3$. We give complementary explicit estimates by averaging
the Rayleigh quotients of plane waves. Since a plane wave has constant
modulus, its boundary term contributes exactly the same shift as for
the constant function.

Let $\omega_d$ denote the volume of the unit ball in $\mathbb{R}^d$, and set
\[
C_d:=\frac{\omega_d}{(2\pi)^d},\qquad
K_d^{\mathrm P}:=\frac{(2\pi)^2}{\omega_d^{2/d}}=C_d^{-2/d}.
\]
For every $\beta\in\mathbb{R}$, the counting function obeys Weyl's law
\[
\mathcal{N}_\Omega(\Lambda;\beta)=C_d|\Omega|\Lambda^{d/2}+o\left(\Lambda^{d/2}\right),
\qquad\text{as }\Lambda\to+\infty,
\]
or, equivalently,
$\lambda_k(\Omega,\beta)|\Omega|^{2/d}=K_d^{\mathrm P}k^{2/d}(1+o(1))$ as $k\to\infty$.
Indeed, the trace inequality bounds the boundary term in absolute
value by $\varepsilon\int_\Omega|\nabla u|^2\,\dr x+
c_\varepsilon\int_\Omega|u|^2\,\dr x$ for every $\varepsilon>0$.
The result follows from the Neumann Weyl law~\cite{NetrusovSafarov}
by the min--max principle.

For $\gamma\ge0$ and $d\ge1$, set
\[
L_{\gamma,d}^{\cl}:=\frac{\Gamma(\gamma+1)}{(4\pi)^{d/2}\Gamma(\gamma+1+d/2)},
\]
so that $L_{0,d}^{\cl}=C_d$.

\begin{proposition}\label{prop:RieszGamma}
Let $d\ge1$, let $\Omega\subset\mathbb{R}^d$ be a bounded Lipschitz domain, and let
$\beta\in\mathbb{R}$. Then, for every $\gamma\ge1$ and $z\in\mathbb{R}$,
\begin{equation}\label{eq:RieszGamma}
\sum_{j=0}^\infty(z-\lambda_j(\Omega,\beta))_+^\gamma
\ge L_{\gamma,d}^{\cl}|\Omega|\left(z-\beta\frac{|\partial \Omega|}{|\Omega|}\right)_+^{\gamma+d/2}.
\end{equation}
In particular, if $d\ge2$ and $\beta_\Omega$ is given by~\eqref{eq:betan} with
$\alpha\in\mathbb{R}$, then
\begin{equation}\label{eq:RieszN}
\sum_{j=0}^\infty(z-\lambda_j(\Omega,\beta_{\Omega}))_+\ge L_{1,d}^{\cl}|\Omega|\left(z-\alpha|\Omega|^{-2/d}\right)_+^{1+d/2}.
\end{equation}
\end{proposition}

We prove Proposition~\ref{prop:RieszGamma} in \S\ref{sec:variational-riesz}.

\begin{remark}
The semiclassical constant in Proposition~\ref{prop:RieszGamma}
coincides with that of the classical Berezin--Li--Yau inequalities for the Dirichlet Laplacian
and is sharp by Weyl's law. The Robin shift is also optimal
among corrections of the form
$c\beta|\partial\Omega|/|\Omega|$, uniformly in $\beta$,
for every fixed $\gamma\ge1$. Indeed, taking
$z=\lambda_0(\Omega,\beta)$ and using
\[
\lambda_0(\Omega,\beta)
=\beta\frac{|\partial\Omega|}{|\Omega|}
+O(\beta^2),\qquad \beta\to0,
\]
shows that $c=1$ is necessary.
\end{remark}

Recall that Kr\"oger's inequality~\cite{Kroger} for the Neumann
eigenvalues reads
\begin{equation}\label{eq:krogerNeumann}
\mu_k(\Omega)|\Omega|^{2/d}\le K_d^{\mathrm{Kr}}k^{2/d},
\qquad
K_d^{\mathrm{Kr}}:=\left(\frac{d+2}{2}\right)^{2/d}K_d^{\mathrm P}
=(2\pi)^2\left(\frac{d+2}{2\omega_d}\right)^{2/d}.
\end{equation}
The Riesz mean bound gives the following analogue for Robin eigenvalues.

\begin{proposition}\label{prop:kroger-affine}
Let $d\ge2$, let $\Omega\subset\mathbb{R}^d$ be a bounded Lipschitz domain, and
let $\beta_\Omega$ be given by~\eqref{eq:betan}. Then, for every $\alpha\ge0$ and every $k\ge0$,
\begin{equation}\label{eq:krogerN}
\lambda_k(\Omega,\beta_\Omega)|\Omega|^{2/d}
\le K_d^{\mathrm{Kr}}k^{2/d}+\frac{d+2}{d}\alpha,
\end{equation}
whereas, for every $\alpha<0$ and every $k\ge0$,
\begin{equation}\label{eq:krogerN-negative}
\lambda_k(\Omega,\beta_\Omega)|\Omega|^{2/d}
\le K_d^{\mathrm{Kr}}k^{2/d}.
\end{equation}
If $\Omega$ satisfies the Neumann P\'olya conjecture~\eqref{eq:polyaN}, then
$K_d^{\mathrm{Kr}}$ in~\eqref{eq:krogerN-negative} can be replaced by $K_d^{\mathrm P}$.
\end{proposition}

The proof is given in \S\ref{sec:variational-kroger}.

\begin{remark}
In dimension two, $K_2^{\mathrm{Kr}}=8\pi$, and
Proposition~\ref{prop:kroger-affine} yields the
coefficient $8\pi$ of $k$, as in Theorem~\ref{thm:robin}, but with
corrections $2\alpha$ for $\alpha\ge0$ and zero for $\alpha<0$.
The sharp planar bound~\eqref{eq:general} improves both corrections
and shows that the coefficient of $k$ cannot be decreased.
\end{remark}

\subsection{A Robin analogue of P\'olya's conjecture}\label{sec:intro-polya}

In arbitrary dimension, P\'olya's conjecture for the Neumann
Laplacian~\cite{Polya} reads
\[
\mathcal{N}^{\mathrm N}_\Omega(\Lambda)\ge C_d|\Omega|\Lambda^{d/2}
\qquad\text{for all }\Lambda\ge0,
\]
or, equivalently,
\begin{equation}\label{eq:polyaN}
\mu_k(\Omega)|\Omega|^{2/d}\le K_d^{\mathrm P}k^{2/d}
\qquad\text{for all }k\ge0.
\end{equation}
Known cases include tiling domains~\cite{Polya,Kellner}, balls and
circular sectors~\cite{FLPS,FLPSNeumann,LiBalls}, annuli, annular sectors
and spherical shells~\cite{DaiSun,DaiSunSectors,LiShells}, several
classes of product domains~\cite{Laptev,HeWang,HJLW}, and simply connected
planar domains~\cite{TWNeumann}. For the corresponding Dirichlet result,
see~\cite{TW}.
P\'olya-type estimates on rectangles and their unions for a fixed
positive Robin parameter were studied in~\cite{FreitasKennedy}.

For a fixed planar domain and a fixed $\alpha$, Weyl's law gives
\[
|\Omega|\lambda_k(\Omega,\alpha/|\partial\Omega|)-\alpha
\sim 4\pi k \qquad\text{as } k\to\infty.
\]
The supremum over all domains and parameters is exactly twice this
leading term. On simply connected domains, however,
Theorem~\ref{thm:low} gives a bound strictly below $4\pi k$ for
$k=1,2$. This suggests the following conjecture.

\begin{conjecture}\label{conj:main}
Let $\Omega\subset\mathbb{R}^2$ be a bounded simply connected Lipschitz
domain. Then, for every $\alpha\in\mathbb{R}$ and every $k\ge0$,
\begin{equation}\label{eq:conj}
\lambda_k\left(\Omega,\frac{\alpha}{|\partial\Omega|}\right)|\Omega|
\le4\pi k+\alpha.
\end{equation}
Equivalently, for every $\Lambda\in\mathbb{R}$,
\[
\mathcal{N}_\Omega\left(\Lambda;\frac{\alpha}{|\partial\Omega|}\right)
\ge\frac{|\Omega|\Lambda-\alpha}{4\pi}.
\]
\end{conjecture}

The case $k=0$ follows from~\eqref{eq:ground}. When $\alpha=0$, the
conjecture is the planar Neumann P\'olya inequality, proved for simply
connected domains in~\cite{TWNeumann}. For $\alpha<0$, monotonicity
alone would only give the upper bound $4\pi k$ for the normalised
Robin eigenvalue.

By the duality in \S\ref{sec:intro-dtn},
Conjecture~\ref{conj:main} is equivalent to the inequalities
\[
|\Omega|\Lambda+|\partial\Omega|\sigma_j(\Lambda)
\le4\pi\left(j+\mathcal{N}^{\mathrm D}_\Omega(\Lambda)\right)
\]
for all $\Lambda\in\mathbb{R}\setminus\operatorname{spec}^{\mathrm D}(\Omega)$
and all $j\ge0$. At $\Lambda=0$ we have the stronger estimate
$\sigma_j(\Omega)|\partial\Omega|\le2\pi j$ by the Hersch--Payne--Schiffer
inequality~\cite{HerschPayneSchiffer}; see also~\cite{GirouardPolterovich}.
Consequently, \eqref{eq:conj} holds for every $k\ge1$ and
$-4\pi k\le\alpha\le-2\pi k$, since then
$\alpha/|\partial\Omega|\le-\sigma_k(\Omega)$ and therefore
$\lambda_k(\Omega,\alpha/|\partial\Omega|)\le0\le4\pi k+\alpha$.

\begin{figure}[htbp]
\centering
\includegraphics{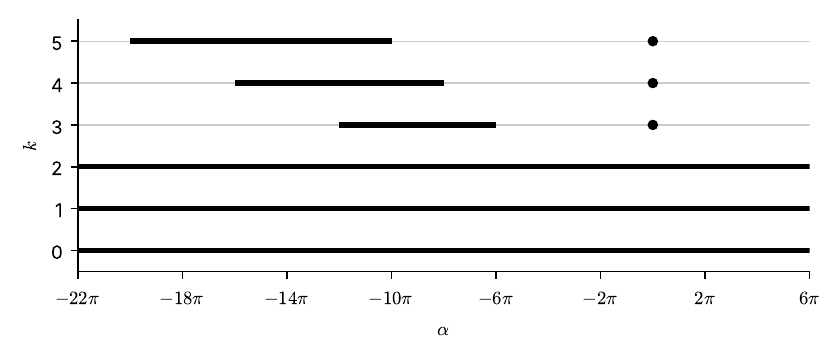}
\caption{The pairs $(\alpha,k)$ for which~\eqref{eq:conj} is established
for all bounded simply connected Lipschitz planar domains: all
$\alpha\in\mathbb{R}$ for $k=0$, by~\eqref{eq:ground}, and for $k=1,2$, by
Theorem~\ref{thm:low}; the intervals $-4\pi k\le\alpha\le-2\pi k$ for
$k\ge3$, by the Hersch--Payne--Schiffer inequality; and $\alpha=0$ for all $k$,
by~\cite{TWNeumann}.}\label{fig:known}
\end{figure}

\begin{figure}[htbp]
\centering
\includegraphics[width=\textwidth]{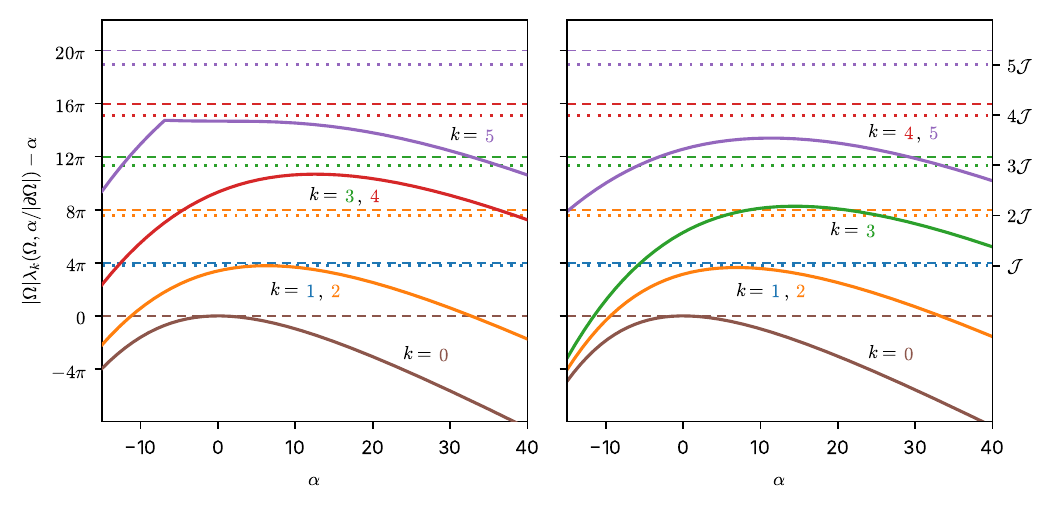}
\caption{The quantities
$|\Omega|\lambda_k(\Omega,\alpha/|\partial\Omega|)-\alpha$, $k=0,\ldots,5$,
as functions of $\alpha$, for the unit disk (left) and the unit square
(right). The dashed and dotted lines indicate the levels $4\pi k$ of bound \eqref{eq:conj},
and $k\mathcal{J}$ of bound \eqref{eq:low},  respectively. The curve with $k=1$ for the disk touches the level
$\mathcal{J}$ at $\alpha=2\pi$. The corner on the curve $k = 5$ for the disk is due to a crossing of two eigenvalue branches at $\alpha\approx -6.860$.}\label{fig:curves}
\end{figure}

\begin{remark}\label{rem:disk-rect}
In the supplement~\cite{LPVsupp} we prove Conjecture~\ref{conj:main}
for disks and rectangles by combining analytic estimates with finite
computer-assisted verifications. We also prove \eqref{eq:conj} for each
fixed $\alpha$ on all sufficiently thin circular annuli.
\end{remark}
The pairs $(\alpha,k)$ for which~\eqref{eq:conj} is known to hold for
every bounded simply connected Lipschitz planar domain are shown in
Figure~\ref{fig:known}. The bound~\eqref{eq:conj} is illustrated in
Figure~\ref{fig:curves} for the unit disk and the unit square.

For $d\ge2$, we shall also consider the inequalities
\begin{equation}\label{eq:hdconj}
\lambda_k(\Omega,\beta_\Omega)|\Omega|^{2/d}
\le K_d^{\mathrm P}k^{2/d}+\alpha,
\end{equation}
and their equivalent counting formulation
\begin{equation}\label{eq:hdconjcount}
\mathcal{N}_\Omega(\Lambda;\beta_\Omega)\ge
C_d|\Omega|\left(\Lambda-\alpha|\Omega|^{-2/d}\right)_+^{d/2},
\end{equation}
where $\beta_\Omega$ is given by~\eqref{eq:betan}.
To pass from \eqref{eq:hdconjcount} to \eqref{eq:hdconj}, take
$\Lambda=\left(K_d^{\mathrm P}k^{2/d}+\alpha\right)|\Omega|^{-2/d}+\varepsilon$, so that the
right-hand side of~\eqref{eq:hdconjcount} exceeds $k$, and let $\varepsilon\downarrow0$.
Conversely, if $\mathcal{N}_\Omega(\Lambda;\beta_\Omega)=m$, then
$\Lambda<\lambda_m(\Omega,\beta_\Omega)$, and \eqref{eq:hdconj} with $k=m$
gives \eqref{eq:hdconjcount}. In terms of the original Robin parameter,
\eqref{eq:hdconj} and~\eqref{eq:hdconjcount} read
\begin{equation}\label{eq:conj-beta}
\lambda_k(\Omega,\beta)\le K_d^{\mathrm P}\left(\frac{k}{|\Omega|}\right)^{2/d}
+\beta\frac{|\partial\Omega|}{|\Omega|},
\qquad
\mathcal{N}_\Omega(\Lambda;\beta)\ge
C_d|\Omega|\left(\Lambda-\beta\frac{|\partial\Omega|}{|\Omega|}\right)_+^{d/2},
\end{equation}
for all $\beta\in\mathbb{R}$. We refer to~\eqref{eq:conj-beta} as the \emph{Robin P\'olya
inequalities}, for the eigenvalues and for the counting function, respectively.

The counting inequality is the formal endpoint $\gamma=0$ of
\eqref{eq:RieszGamma}. For each fixed domain and parameter it holds at
sufficiently high energies whenever the two-term Weyl law
\[
\mathcal{N}_\Omega(\Lambda;\beta)=C_d|\Omega|\Lambda^{d/2}
+\frac{C_{d-1}}{4}|\partial\Omega|\Lambda^{(d-1)/2}
+o\left(\Lambda^{(d-1)/2}\right),
\qquad\text{as }\Lambda\to+\infty,
\]
holds, since the shift affects the leading term by only
$O(\Lambda^{d/2-1})$. This applies, in particular, to smooth domains
satisfying the billiard non-periodicity condition~\cite{Ivrii,SafarovVassiliev}.

The product principle in Theorem~\ref{thm:general-product}, based on
Proposition~\ref{prop:RieszGamma}, extends the Robin P\'olya inequalities
from a factor of dimension at least two to its product with any bounded
Lipschitz domain. In particular, in view of Remark~\ref{rem:disk-rect},
the inequalities hold for cuboids and circular cylinders in any dimension.

The one-dimensional analogue fails for parameters of either sign,
as we show in \S\ref{sec:interval}.

In dimension three, the Robin P\'olya inequalities~\eqref{eq:conj-beta} may fail even for domains whose closure is homeomorphic to a closed ball. Indeed, for every $\beta\ne0$ and every sufficiently large $k$, we construct in~\cite[Theorem~S1.6 and \S S6]{LPVsupp} an explicit example of such a domain for which the first inequality in~\eqref{eq:conj-beta} does not hold.

It would be interesting to know whether the Robin P\'olya inequalities are true for all bounded convex domains in dimensions $d\ge3$.

\section{Sharp bounds for Robin eigenvalues}\label{sec:sharp}
\subsection{Eigenvalues associated with measures}\label{sec:sharp-measures}
The variational definition~\eqref{eq:radon-var} also makes sense for
arbitrary signed Radon measures on $\partial\Omega$. We denote the
quadratic form in its numerator by $q_\nu$.

Let $\mathfrak{Bil}[H^1(\Omega)]$ denote the space of continuous
bilinear forms on $H^1(\Omega)$. We write
$\nu\in\mathfrak{Bil}[H^1(\Omega)]$ for a signed Radon measure
$\nu$ on $\overline\Omega$ if the bilinear form
\[
(u,v)\mapsto\int_{\overline\Omega}uv\,\dr\nu,
\qquad u,v\in C^\infty(\overline\Omega),
\]
extends continuously to $H^1(\Omega)\times H^1(\Omega)$.
If $\nu\in\mathfrak{Bil}[H^1(\Omega)]$, the infimum in~\eqref{eq:radon-var}
can equivalently be taken over subspaces of $H^1(\Omega)$, by density.
If, in addition, the embedding $H^1(\Omega)\to L^2(\partial\Omega,\nu_-)$
is compact, where $\nu=\nu_+-\nu_-$ is the Jordan decomposition, then
these are the eigenvalues of the associated semibounded self-adjoint Robin
operator with compact resolvent; see~\cite[Example~1.21]{Vin}.
Indeed, compactness of this embedding gives, for every $\varepsilon>0$,
\[
\int_{\partial\Omega}|u|^2\,\dr\nu_-
\le\varepsilon\|u\|_{H^1(\Omega)}^2+C_\varepsilon\|u\|_{L^2(\Omega)}^2.
\]
Together with boundedness of the measure form and nonnegativity of
$\nu_+$, this implies that $q_\nu+c\|\cdot\|_{L^2(\Omega)}^2$
defines an equivalent squared norm on $H^1(\Omega)$ for sufficiently
large $c$. The compactness of $H^1(\Omega)\hookrightarrow L^2(\Omega)$
then gives compact resolvent.

The class $\mathfrak{Bil}[H^1(\Omega)]$ includes, in particular,
boundary measures with densities in $L^p(\partial\Omega)$ for $p\ge d-1$
if $d\ge3$, and for $p>1$ if $d=2$, by the trace theorem.
It also includes signed measures in $W^{1,p}(\Omega)^*$ for
$p=d/(d-1)$ if $d\ge3$, and for any $1<p<2$ if $d=2$, in view of the
continuity of the multiplication map
$H^1(\Omega)\times H^1(\Omega)\to W^{1,p}(\Omega)$, where $H^1=W^{1,2}$;
see~\cite[Lemma~4.9]{GKL}.

For $0\ne\eta\in\mathcal M_+^c(\overline\Omega)$, the weighted Neumann
variational eigenvalues are defined by
\begin{equation}\label{eq:weighted-var}
\mu_k(\Omega,\eta):=
\inf_{\substack{V\subset C^\infty(\overline\Omega)\\\dim V=k+1}}
\sup_{u\in V\setminus\{0\}}
\frac{\displaystyle\int_\Omega|\nabla u|^2\,\dr x}
{\displaystyle\int_{\overline\Omega}|u|^2\,\dr\eta},
\end{equation}
where a quotient with vanishing denominator is taken to be $+\infty$
(but note that the eigenvalues $\mu_k(\Omega,\eta)$ are always finite for nonatomic measures).
In particular,
\[
\mu_k(\Omega,\dr x)=\mu_k(\Omega),\qquad
\mu_k(\Omega,\dr s)=\sigma_k(\Omega).
\]
The normalised weighted eigenvalues are invariant under rescaling the
measure, since
\[
\mu_k(\Omega,t\eta)=t^{-1}\mu_k(\Omega,\eta),\qquad t>0.
\]
Both $\mu_k(\Omega,\eta)$ and $\lambda_k(\Omega,\nu)$ are upper semicontinuous
with respect to weak-* convergence of measures, as follows from their variational definitions (see also
\cite[Proposition~1.1]{Kok}).

\subsection{Signed potentials on a domain}\label{sec:sharp-potentials}
For a quadratic form $q$ with domain $\mathcal D(q)$, set
\[
\operatorname{ind}q:=\sup\{\dim E:\ E\subset\mathcal D(q)\text{ a subspace},\
q[u]<0\text{ for all }u\in E\setminus\{0\}\}.
\]
Unless otherwise specified, we always take $\mathcal D(q)=C^\infty(\overline\Omega)$.
For a symmetric operator, we use the index of its quadratic form.
We first establish a version of the signed-potential reduction of
\cite[Lemma~3.1]{GNS} for Schr\"odinger operators
$-\Delta-V$ with Neumann boundary conditions.

\begin{lemma}\label{lem:signed-potentials}
Let $\Omega\subset\mathbb{R}^d$ be a bounded Lipschitz domain,
$k\ge0$, and $M>0$. The set
\[
\operatorname*{argmax}\left\{\int_\Omega V\,\dr x:
\|V\|_{L^\infty(\Omega)}\le M,\
\operatorname{ind}(-\Delta-V)\le k\right\}
\]
is nonempty and consists of nonnegative potentials.
\end{lemma}

\begin{proof}
Since the index is lower semicontinuous under weak-* convergence
of potentials (an easy consequence of the definition; cf.~\cite[Lemma~2.1]{GNS}), the admissible set is weak-* compact in
$L^\infty(\Omega)$, and the supremum is attained.

Let $V$ be a maximiser. If $V=M$ almost everywhere, there is
nothing to prove. Otherwise, $\ker(-\Delta-V)\ne\{0\}$, since
in the absence of a kernel a sufficiently small variation towards
$M$ would preserve the index and increase the integral of $V$.

Let $u_1,\ldots,u_m$ be a real $L^2(\Omega)$-orthonormal basis
of $\ker(-\Delta-V)$. For $D=\widetilde V-V$, where
$\|\widetilde V\|_{L^\infty(\Omega)}\le M$, set
\[
B_D=\left(\int_\Omega D u_i u_j\,\dr x\right)_{i,j=1}^m.
\]
By maximality of $V$, there is no such direction $D$ satisfying
\[
\int_\Omega D\,\dr x>0,\qquad B_D<0,
\]
since the latter condition implies that
$\operatorname{ind}(-\Delta-V-tD)=\operatorname{ind}(-\Delta-V)$
for sufficiently small $t>0$.

By separation of convex cones, there exist $c\ge0$ and a positive
semidefinite matrix $P$, not both zero, such that
\[
c\int_\Omega D\,\dr x-\operatorname{tr}(PB_D)\le0
\qquad\text{for all }D=\widetilde V-V,\quad
\|\widetilde V\|_{L^\infty(\Omega)}\le M.
\]
In fact, $c>0$, since $B_{-M-V}<0$ by the identity
\[
\int_\Omega(M+V)|u|^2\,\dr x
=M\int_\Omega|u|^2\,\dr x+\int_\Omega|\nabla u|^2\,\dr x,
\qquad u\in\ker(-\Delta-V).
\]
Diagonalising $P/c$, we obtain a vector-valued function $U \in H^1(\Omega, \mathbb{R}^m)$
with components in $\ker(-\Delta-V)$ satisfying
\[
\int_\Omega(1-|U|^2)(\widetilde V-V)\,\dr x\le0
\qquad\text{for all }\|\widetilde V\|_{L^\infty(\Omega)}\le M.
\]
In particular, almost everywhere, $V=M$ on $\{|U|<1\}$ and $V=-M$ on $\{|U|>1\}$.
Testing $-\Delta U=VU$ with $(1-|U|^{-1})_+U = U - \operatorname{proj}_{\overline{\mathbb{B}^m}} U \in H^1(\Omega, \mathbb{R}^m)$ (extended by zero where $U=0$) gives
\[
0\le
\int_\Omega\nabla U\cdot\nabla\left((1-|U|^{-1})_+U\right)\,\dr x
=-M\int_{\{|U|>1\}}|U|(|U|-1)\,\dr x.
\]
Consequently, $|U|\le1$ almost everywhere. By interior elliptic
regularity, $|U|^2\in W^{2,p}_{\mathrm{loc}}(\Omega)$ for every
$1\le p<\infty$. Since the weak gradient of a Sobolev function vanishes almost
everywhere on its level sets, applying this property successively
to $|U|^2$ and its first derivatives yields
$\Delta|U|^2=0$ almost everywhere on $\{|U|=1\}$.
It follows from the identity $\tfrac12\Delta|U|^2=|\nabla U|^2-V|U|^2$ that
\[
V=
\begin{cases}
M & \text{on }\{|U|<1\},\\
|\nabla U|^2 & \text{on }\{|U|=1\},
\end{cases}
\]
almost everywhere in $\Omega$. Hence $V\ge0$.
\end{proof}
\begin{remark}
Lemma~\ref{lem:signed-potentials} generalises the signed-potential
optimisation argument of~\cite{GNS} from closed manifolds to bounded
Lipschitz domains in arbitrary dimensions. It also gives a shorter proof of the
nonnegativity of every maximising potential and applies to any $M>0$,
rather than only to sufficiently large $M$ as in~\cite{GNS}.
\end{remark}

\subsection{The weighted Neumann and Steklov suprema}\label{sec:sharp-weighted}
For $k\ge1$, \cite[Corollary~1.9]{Vin} identifies
$\Lambda_k^{\mathrm N}(\Omega)$ in~\eqref{eq:weighted-sup} with the supremum
over nonnegative $L^1$ densities. If $\rho\in L^1(\Omega)$ is nonnegative
and nonzero, set $\rho_j=\min\{\rho,j\}$. The min--max principle gives
$\mu_k(\Omega,\rho_j\,\dr x)\ge
\mu_k(\Omega,\rho\,\dr x)$, while
$\int_\Omega\rho_j\,\dr x\to\int_\Omega\rho\,\dr x$. Thus it suffices to take
bounded nonnegative densities. Equivalently, by rescaling the weights $V:=\mu_k(\Omega,\rho\,\dr x)\rho$
and using min--max (see also~\cite[\S2]{KNPP}),
\begin{equation}\label{eq:weighted-potential}
\begin{split}
\Lambda_k^{\mathrm N}(\Omega) &=
\sup\left\{\int_\Omega V\,\dr x:\
0\le V\in L^\infty(\Omega),\ \operatorname{ind}(-\Delta-V)\le k\right\}
\\ &= \sup\left\{\int_\Omega V\,\dr x:\
V\in L^\infty(\Omega),\ \operatorname{ind}(-\Delta-V)\le k\right\},
\end{split}
\end{equation}
where the last equality follows from Lemma~\ref{lem:signed-potentials}.
One may further restrict to smooth strictly positive densities
in the weighted Neumann supremum, by approximation in
$L^p(\Omega)$, $p>d/2$, and the Sobolev embedding;
cf.~\cite[Proposition~5.1]{GKL}.

Extending a nonnegative admissible potential in~\eqref{eq:weighted-potential}
by zero to a smooth domain $\widetilde\Omega\supset\overline\Omega$
does not increase the index, since restriction to $\Omega$ decreases
the Dirichlet energy. Consequently,
\[
\Lambda_k^{\mathrm N}(\Omega)
\le\Lambda_k^{\mathrm N}(\widetilde\Omega).
\]
Since $\widetilde\Omega$ can be chosen with volume arbitrarily close
to $|\Omega|$, the supremum in~\eqref{eq:weighted-sup} is unchanged
if restricted to smooth domains.

Taking $\eta=\dr s$ in the weighted Neumann problem gives the Steklov
eigenvalues, so the right-hand side of~\eqref{eq:steklov-sup} is at most
$\mathcal{W}_{d,k}$. Conversely, for a bounded smooth domain and a smooth
positive density $\rho$, \cite[Theorem~1.11]{GKL} provides perforated
domains $\Omega_\varepsilon$ such that $|\Omega_\varepsilon|\to|\Omega|$ and
\[
\sigma_k(\Omega_\varepsilon)|\partial\Omega_\varepsilon|
\to\mu_k(\Omega,\rho\,\dr x) \int_\Omega\rho\,\dr x.
\]
The domains may be chosen smooth and connected, since the construction
removes finitely many disjoint interior balls. Taking the supremum over
smooth positive densities and smooth domains establishes~\eqref{eq:steklov-sup},
including the assertion that its supremum is unchanged if restricted
to smooth domains.

In~\eqref{eq:explicit-constants}, the weighted maximisers for $d\ge7$ and
$k=2$ in~\cite[Theorem~1.6]{VinSteklov} are pairs of balls. To see that the
same sharp constant is obtained within the class of connected smooth
domains, truncate the extremal potentials on two disjoint balls and
extend them by zero to smooth connected domains containing the balls,
whose volumes tend to the sum of their volumes. Such domains are obtained
by joining the balls with a thin tube and smoothing from outside.
The index of the form is at most two, by restriction to the two balls
and nonnegativity of the Dirichlet energy in the complement. Truncation
preserves the index and recovers the full mass in the limit.

\subsection{Proof of the upper bound}\label{sec:sharp-upper}
We claim that, for every $\eta\in\mathcal M^c(\overline\Omega)$,
\begin{equation}\label{eq:index}
\eta(\overline\Omega)\le\mathcal{W}_{d,k}|\Omega|^{(d-2)/d}
\qquad\text{if }\operatorname{ind}q_{-\eta}\le k,
\quad
q_{-\eta}[u]:=\int_\Omega|\nabla u|^2\,\dr x  -\int_{\overline\Omega}|u|^2\,\dr\eta,
\end{equation}
where the form is initially defined on $C^\infty(\overline\Omega)$.
For bounded potentials this follows from~\eqref{eq:weighted-potential} and the definition of $\mathcal W_{d,k}$.
We now prove the assertion for general measures.

Without loss of generality, we may assume that
$\operatorname{supp}\eta\Subset\Omega$. Indeed, extending $\eta$ by
zero to a larger bounded Lipschitz domain containing $\overline\Omega$
does not increase the index, since restriction to $\Omega$ decreases
the Dirichlet energy. The volume of the larger domain can be chosen
arbitrarily close to $|\Omega|$.

Write $q=q_{-\eta}$ and consider the Hilbert space
\[
\mathcal H=\overline{\{(u,u):u\in C^\infty(\overline\Omega)\}}
^{\,H^1(\Omega)\oplus L^2(|\eta|)}.
\]
The form $q$ extends to a bounded quadratic form on $\mathcal H$ by
\[
q[(u,f)]=\int_\Omega|\nabla u|^2\,\dr x
-\int_\Omega|f|^2\,\dr\eta.
\]
Its index is still at most $k$, by density. Let $P:\mathcal H\to
H^1(\Omega)$ be the projection onto the first component and set
$K=\ker P$.

We first show that, for every $(0,f)\in K$, one has $f=0$
$\eta_+$-almost everywhere. Indeed, $K$ is invariant under multiplication by smooth functions.
Since $|f|^2|\eta|$ is a Radon measure, continuous functions, and
hence smooth functions, are dense in $L^2(|f|^2|\eta|)$.
By closedness of $K$, we obtain $(0,\mathbf1_A f)\in K$ for every
Borel set $A$. If $\int_\Omega |f|^2\,\dr\eta_+>0$, nonatomicity
and mutual singularity of $\eta_+$ and $\eta_-$ allow us to choose
$k+1$ disjoint Borel sets $A_0,\ldots,A_k$ satisfying
\[
\int_{A_i}|f|^2\,\dr\eta_+>0,\qquad \eta_-(A_i)=0.
\]
The corresponding elements $(0,\mathbf1_{A_i}f)$ span a
negative subspace of dimension $k+1$, a contradiction.

It follows that $q$ is nonnegative on $K$. Moreover, $K$ and its
$\mathcal{H}$-orthogonal complement $K^\perp$ are $q$-orthogonal:
for $(0,f)\in K$ and $(v,g)\in K^\perp$, we have
\[
q((0,f),(v,g))
=\int_\Omega fg\,\dr\eta_-
=\int_\Omega fg\,\dr|\eta|=0.
\]

Consequently, a maximal negative subspace can be chosen in $K^\perp$.
Let $z_1,\ldots,z_m$, $m\le k$, be a basis of such a subspace with
$q(z_i,z_j)=-\delta_{ij}$. Taking its $q$-orthogonal complement gives
\[
q[z]\ge-\sum_{i=1}^m|q(z,z_i)|^2,\qquad z\in\mathcal H.
\]
Each functional $q(\cdot,z_i)$ vanishes on $K$. Consider the dual
operator
\[
P^*:H^1(\Omega)^*\to\mathcal H^*,\qquad P^*L=L\circ P.
\]
Since
\[
\overline{\operatorname{im}P^*}
=\{\ell\in\mathcal H^*:\ell|_K=0\},
\]
the functionals $q(\cdot,z_i)$ can be approximated in
$\mathcal H^*$ by $L_i\circ P$, with $L_i\in H^1(\Omega)^*$.
Thus, for every $0<\delta<1$, we can choose $L_1,\ldots,L_m$ so that
\[
q[z]\ge-2\sum_{i=1}^m|L_i(Pz)|^2
-\frac{\delta}{2}\|z\|_{\mathcal H}^2.
\]
Setting $\eta_\delta=(1-\delta)\eta-\delta|\eta|-\delta\,\dr x$,
we obtain, for all $u\in C^\infty(\overline\Omega)$,
\begin{equation}\label{eq:coercive-index}
q_{-\eta_\delta}[u]
=(1-\delta)q[(u,u)]+\delta\|(u,u)\|_{\mathcal H}^2
\ge\frac{\delta}{2}\|u\|_{H^1(\Omega)}^2
-2\sum_{i=1}^m|L_i(u)|^2.
\end{equation}
In particular, this yields a coercivity estimate on the smooth
functions in the subspace
\[
H=\bigcap_{i=1}^m\ker L_i\subset H^1(\Omega),
\qquad \operatorname{codim}H\le k.
\]

Let $\chi\in C_0^\infty(\Omega)$ be equal to one in a neighbourhood
of $\operatorname{supp}\eta$ and put $T_h(x)=x+\chi(x)h$ for
$h\in\mathbb R^d$. For sufficiently small $|h|$, the maps $T_h$
are smooth diffeomorphisms of $\Omega$, acting by translation
on $\operatorname{supp}\eta$. Let $\varphi_\varepsilon$ be a standard nonnegative mollifier
supported in $\{|h|<\varepsilon\}$. The measures
\begin{equation}\label{eq:averaged-meas}
\eta_{\delta,\varepsilon}
:=\int_{\mathbb R^d}(T_h)_*[\eta_\delta]\,\varphi_\varepsilon(h)\,\dr h
\end{equation}
have smooth bounded densities: the terms involving $\eta$ and
$|\eta|$ are ordinary convolutions, while the Lebesgue measure
term is averaged against smooth Jacobian densities, $\int_{\mathbb R^d}|\det DT_h^{-1}|\, \varphi_\varepsilon(h)\,\dr h$.
Since each $T_h$ is a diffeomorphism of $\Omega$,
\[
\eta_{\delta,\varepsilon}(\Omega)=\eta_\delta(\Omega).
\]

We claim that for each $i$,
\[
\sup_{\substack{u\in H\\\|u\|_{H^1(\Omega)}=1}}
|L_i(u\circ T_h)|\to 0\qquad \text{as } h\to0.
\]
Indeed, the adjoints of the composition operators $u\mapsto u\circ T_h$
converge strongly to the identity on $H^1(\Omega)$:
this follows by a change of variables in the $H^1(\Omega)$ inner product and the $C^1$ convergence $T_h\to\operatorname{Id}$.
Moreover, composition with $T_h$ preserves both the $H^1$ norm
and the Dirichlet energy up to a factor $1+o(1)$, uniformly in $u$. Applying~\eqref{eq:coercive-index} to
$u\circ T_h$ and averaging as in~\eqref{eq:averaged-meas}, we obtain
\[
q_{-\eta_{\delta,\varepsilon}}[u]
\ge\left(\frac{\delta}{2}-o(1)\right)\|u\|_{H^1(\Omega)}^2,
\qquad u\in H\cap C^\infty(\overline\Omega),
\qquad \varepsilon\to0.
\]
For sufficiently small $\varepsilon$, the form is nonnegative
on $H\cap C^\infty(\overline\Omega)$. Since $\operatorname{codim}H\le k$, we obtain
$\operatorname{ind}q_{-\eta_{\delta,\varepsilon}}\le k$.
Applying the bounded-potential case of~\eqref{eq:index} yields
\[
(1-\delta)\eta(\Omega)-\delta|\eta|(\Omega)-\delta|\Omega|
=\eta_{\delta,\varepsilon}(\Omega)
\le\mathcal W_{d,k}|\Omega|^{(d-2)/d}.
\]
Letting $\delta\downarrow0$ proves~\eqref{eq:index}.

For $\Lambda\in\mathbb R$ and $\nu$ as in Theorem~\ref{thm:general},
apply~\eqref{eq:index} to $\dr\eta=\Lambda\,\dr x-\dr\nu$ on
$\overline\Omega$. If $\lambda_k(\Omega,\nu)>-\infty$, take
$\Lambda=\lambda_k(\Omega,\nu)$. The min--max definition gives
$\operatorname{ind}q_{-\eta}\le k$: otherwise a $(k+1)$-dimensional
negative subspace would have maximal Rayleigh quotient strictly
less than $\Lambda$. This proves~\eqref{eq:measure-bound}, which
is trivial if $\lambda_k(\Omega,\nu)=-\infty$.

As noted in Remark~\ref{rem:atoms}, the proof also applies if only
$\nu_-$ is required to be nonatomic. Indeed, the sole use of nonatomicity in the
proof of~\eqref{eq:index} is the subdivision of the measure
$|f|^2\eta_+$, so it suffices that $\eta_+$ be nonatomic. For
$\dr\eta=\Lambda\,\dr x-\dr\nu$ this follows from the nonatomicity
of $\nu_-$.

\subsection{Sharpness for negative parameters}\label{sec:sharp-neg}
By the variational characterisations of Robin and Steklov
eigenvalues, for every $b\ge0$,
\[
\#\{j:\lambda_j(\Omega,-b)<0\}
=\operatorname{ind}q_{-b}
=\#\{j:\sigma_j(\Omega)<b\},
\]
where
\[
q_{-b}[u]=\int_\Omega|\nabla u|^2\,\dr x
-b\int_{\partial\Omega}|u|^2\,\dr s.
\]
Taking $\beta=-\sigma_k(\Omega)<0$ with $k \geq 1$, we obtain
$\lambda_k(\Omega,\beta)\ge0$, and hence
\[
|\Omega|^{(2-d)/d}\left(|\Omega|\lambda_k(\Omega,\beta)
-\beta|\partial\Omega|\right)
\ge|\Omega|^{(2-d)/d}|\partial\Omega|\sigma_k(\Omega).
\]
Together with~\eqref{eq:steklov-sup} and~\eqref{eq:measure-bound},
this proves the second equality in~\eqref{eq:sharp}.
\subsection{Sharpness for positive parameters}
Fix $k\ge1$ and $\delta>0$, and denote by $\mu_k(-\Delta+W)$ the
$k$th Neumann eigenvalue of a Schr\"odinger operator with potential $W$.
By the reduction to smooth domains and potentials in
\S\ref{sec:sharp-weighted}, there exist a bounded smooth domain
$\Omega$ and a smooth positive potential $V$ on $\overline\Omega$
such that, after rescaling the potential,
\[
\mu_k(-\Delta-V)=0,\qquad
|\Omega|^{(2-d)/d}\int_\Omega V\,\dr x>\mathcal{W}_{d,k}-\delta.
\]
Choose $C>\max_{\overline\Omega}V$ and put $W=C-V>0$. Then
$\mu_k(-\Delta+W)=C$. For any fixed $b>0$, the $k$-th
eigenvalue of the same Schr\"odinger operator with outer Robin parameter
$b$, denoted by $\lambda_k^b(-\Delta+W)$, is at least $C$ by monotonicity.

By~\cite[Theorem~1.5]{Lo}, there are smooth connected perforated domains
$\Omega_\varepsilon\subset\Omega$ on which the Robin parameter is $b$ on
every boundary component, such that
\[
\lambda_k(\Omega_\varepsilon,b)\to\lambda_k^b(-\Delta+W),
\qquad |\Omega_\varepsilon|\to|\Omega|,\qquad
b|\partial\Omega_\varepsilon|\to b|\partial\Omega|+\int_\Omega W\,\dr x.
\]
The volume convergence follows from the proof of
\cite[Proposition~3.2]{Lo}, while the convergence of the boundary measures
follows from~\cite[Corollary~3.13]{Lo}, applied to the constant
test function $1$.

It follows that
\begin{align*}
&\lim_{\varepsilon\to0}|\Omega_\varepsilon|^{(2-d)/d}
\left(|\Omega_\varepsilon|\lambda_k(\Omega_\varepsilon,b)
-b|\partial\Omega_\varepsilon|\right)\\
&\qquad\ge |\Omega|^{(2-d)/d}
\left(\int_\Omega V\,\dr x-b|\partial\Omega|\right)
>\mathcal{W}_{d,k}-\delta-b|\partial\Omega||\Omega|^{(2-d)/d}.
\end{align*}
Letting $b\downarrow0$ and then $\delta\downarrow0$ proves the first
sharpness assertion in~\eqref{eq:sharp} for $k\ge1$. The case $k=0$ was
dealt with in \S\ref{sec:intro-main}. This completes the proof of
Theorem~\ref{thm:general}.

\section{Variational bounds}\label{sec:variational}
\subsection{Riesz means}\label{sec:variational-riesz}

\begin{proof}[Proof of Proposition~\ref{prop:RieszGamma}]
The Robin form $q_\beta$ is closed and bounded below on $H^1(\Omega)$ for every real $\beta$, by the trace inequality, and the corresponding operator has compact resolvent. Let $u_j$ be an orthonormal eigenbasis and put $f_\xi(x)=\er^{\ir\xi\cdot x}$, $\xi\in\mathbb{R}^d$. Then
\[
\|f_\xi\|_{L^2(\Omega)}^2=|\Omega|,\qquad
q_\beta[f_\xi]=|\Omega||\xi|^2+\beta|\partial\Omega|,
\]
and, by Plancherel's identity,
$\int_{\mathbb{R}^d}|\langle u_j,f_\xi\rangle|^2\,\dr\xi=(2\pi)^d$ for every $j$.

Fix $\xi\in\mathbb{R}^d$. By Parseval's identity and the spectral
decomposition of $q_\beta$, the numbers
$|\langle u_j,f_\xi\rangle|^2/|\Omega|$ are nonnegative and sum to one,
and the corresponding weighted mean of the eigenvalues
$\lambda_j(\Omega,\beta)$ is
$q_\beta[f_\xi]/|\Omega|=|\xi|^2+\beta|\partial\Omega|/|\Omega|$.
Since $x\mapsto(z-x)_+^\gamma$ is convex for $\gamma\ge1$, Jensen's
inequality gives
\[
\sum_{j=0}^\infty(z-\lambda_j(\Omega,\beta))_+^\gamma
|\langle u_j,f_\xi\rangle|^2
\ge |\Omega|\left(z-|\xi|^2-\beta\frac{|\partial\Omega|}{|\Omega|}\right)_+^\gamma.
\]
We integrate in $\xi$ over $\mathbb{R}^d$, using Plancherel's identity
on the left and the radial integral
\[
\int_{\mathbb{R}^d}\left(a-|\xi|^2\right)_+^\gamma\,\dr\xi
=(2\pi)^dL_{\gamma,d}^{\cl}\,a_+^{\gamma+d/2},\qquad a\in\mathbb{R},
\]
on the right, and arrive at~\eqref{eq:RieszGamma}.
\end{proof}

\subsection{Kr\"oger-type eigenvalue bounds}\label{sec:variational-kroger}

The Riesz mean estimates also give bounds for individual eigenvalues.
Let $d\ge2$, let $\beta_\Omega$ be given by~\eqref{eq:betan}, and set
\[
\varepsilon_0:=
\alpha-\lambda_0(\Omega,\beta_\Omega)|\Omega|^{2/d}\ge0,
\qquad
\kappa_k:=K_d^{\mathrm{Kr}}k^{2/d}.
\]
The quantity $\varepsilon_0$ is $|\Omega|^{2/d}$ times the difference between the Rayleigh
quotient of the constant function and the zeroth Robin eigenvalue; see~\eqref{eq:ground}.
It is scale invariant and is $O(\alpha^2)$ as
$\alpha\to0$ for fixed $\Omega$. For $\alpha\ge0$,
we also have $\varepsilon_0\le\alpha$.

\begin{theorem}
\label{thm:kroger}
Let $d\ge2$, let $\Omega\subset\mathbb{R}^d$ be a bounded Lipschitz domain, and
let $\alpha\in\mathbb{R}$. For $k\ge1$, let $y_k$ be the unique positive solution of
\[
y^{1+d/2}=\kappa_k^{d/2}\left(y+\varepsilon_0\right).
\]
Then, for every $k\ge1$,
\begin{equation}\label{eq:krogerN-either}
\lambda_k(\Omega,\beta_\Omega)|\Omega|^{2/d}
\le\alpha+y_k
\le\alpha+
\kappa_k^{1-2/d}
\left(\kappa_k+\varepsilon_0\right)^{2/d}
\le\alpha+\kappa_k+\frac2d\varepsilon_0.
\end{equation}
For $\alpha\ge0$, this also gives
\begin{equation}\label{eq:krogerN-nonlinear}
\lambda_k(\Omega,\beta_\Omega)|\Omega|^{2/d}
\le\alpha+
\kappa_k^{1-2/d}(\kappa_k+\alpha)^{2/d},
\end{equation}
and the affine bound~\eqref{eq:krogerN} follows.
\end{theorem}

\begin{proof}
Let $k\ge1$, and write
$\lambda_j=\lambda_j(\Omega,\beta_\Omega)$.
If $\lambda_k\le \alpha|\Omega|^{-2/d}$, there is nothing to prove.
Otherwise, for $\alpha|\Omega|^{-2/d}<z<\lambda_k$, inequality~\eqref{eq:RieszN} gives
\[
L_{1,d}^{\cl}|\Omega|\left(z-\alpha|\Omega|^{-2/d}\right)^{1+d/2}
\le\sum_{j=0}^\infty(z-\lambda_j)_+
\le k(z-\lambda_0)
=k\left(z-(\alpha-\varepsilon_0)|\Omega|^{-2/d}\right).
\]
Let $z\uparrow\lambda_k$ and put $y=\lambda_k|\Omega|^{2/d}-\alpha>0$. Since
$L_{1,d}^{\cl}=\frac{2}{d+2}C_d$, we have
$\left(k/L_{1,d}^{\cl}\right)^{2/d}=\kappa_k$, and therefore
\[
y^{1+d/2}\le\kappa_k^{d/2}\left(y+\varepsilon_0\right).
\]
The function $y\mapsto y^{d/2}-\kappa_k^{d/2}\left(1+\varepsilon_0/y\right)$ is
strictly increasing on $(0,+\infty)$, has a negative limit (possibly $-\infty$) at zero, and tends to $+\infty$ as $y\to+\infty$.
Hence, it vanishes at exactly one point $y_k$, and the last inequality is
equivalent to $y\le y_k$. This proves the first inequality
in~\eqref{eq:krogerN-either}. The same function is nonpositive at $y=\kappa_k$, so
that $y_k\ge\kappa_k$ and
\[
y_k^{d/2}=\kappa_k^{d/2}\left(1+\frac{\varepsilon_0}{y_k}\right)
\le\kappa_k^{d/2}\left(1+\frac{\varepsilon_0}{\kappa_k}\right),
\]
which is the second inequality in~\eqref{eq:krogerN-either}; the third follows
from Bernoulli's inequality, since $2/d\le1$. For $\alpha\ge0$, we have
$\varepsilon_0\le\alpha$, which gives~\eqref{eq:krogerN-nonlinear}
and~\eqref{eq:krogerN}.
\end{proof}

\begin{proof}[Proof of Proposition~\ref{prop:kroger-affine}]
Let $\alpha\ge0$. For $k\ge1$, the bound~\eqref{eq:krogerN} is contained in
Theorem~\ref{thm:kroger}; for $k=0$ it follows from~\eqref{eq:ground}.
Let now $\alpha<0$. Then $q_{\beta_\Omega}[u]\le q_0[u]$ for all $u\in H^1(\Omega)$,
and therefore $\lambda_k(\Omega,\beta_\Omega)\le\mu_k(\Omega)$ by the min--max principle.
The remaining statements follow from Kr\"oger's
bound~\eqref{eq:krogerNeumann} and from~\eqref{eq:polyaN}, respectively.
\end{proof}

\subsection{The one-dimensional case}\label{sec:interval}

On an interval $(0,\ell)$, the Dirichlet and Neumann P\'olya bounds are equalities:
with indexing starting at $k=0$, the eigenvalues are respectively $\pi^2(k+1)^2/\ell^2$ and $\pi^2k^2/\ell^2$.
For $\Omega=(0,\ell)$, the normalisation~\eqref{eq:betan} with $d=1$ gives
$\beta_\Omega=\alpha/(2\ell)$, since $|\partial\Omega|=2$, and $K_1^{\mathrm P}=\pi^2$. The
one-dimensional analogue of~\eqref{eq:hdconj} is therefore
$\lambda_k(\Omega,\alpha/(2\ell))\ell^2\le\pi^2k^2+\alpha$.
It can fail for either sign of the parameter.

\begin{proposition}\label{prop:interval}
Let $\Omega=(0,\ell)$ and $\beta=\alpha/(2\ell)$, with $\alpha>0$.
Then the differences
\[
D_k:=\lambda_k(\Omega,\beta)\ell^2-\pi^2k^2,
\qquad k\ge0,
\]
are strictly increasing in $k$ and converge to $2\alpha$ as $k\to\infty$.
Thus, the one-dimensional analogue of \eqref{eq:hdconj}
fails for every $\alpha>0$, whereas replacing $\alpha$ by
$2\alpha$ gives a sharp bound.
\end{proposition}
\begin{proof}
Put $q_k=\sqrt{\lambda_k((0,\ell),\beta)}$.
The Robin boundary conditions give
$q_k\ell+2\arctan(q_k/\beta)=(k+1)\pi$.
Thus, setting $\delta_k=2\arctan(\beta/q_k)$, we have
$q_k\ell=k\pi+\delta_k$. Then
\[
D_k=2q_k\ell\,\delta_k-\delta_k^2.
\]
Set $h(q)=2q\arctan(\beta/q)$. If $x=\beta/q$, then
\[
\frac12h'(q)=\arctan x-\frac{x}{1+x^2}>0\qquad(x>0),
\]
since the expression on the right vanishes at $x=0$ and has derivative $2x^2/(1+x^2)^2$. Thus $h(q_k)$ is strictly increasing in $k$, while $\delta_k$ is strictly decreasing. Hence $D_k=2\ell h(q_k)-\delta_k^2$ is strictly increasing.
Finally, $q_k\to\infty$, so $h(q_k)\to2\beta$ and
$\delta_k\to0$. Therefore $D_k\to4\beta\ell=2\alpha$.
In particular, $D_k<2\alpha$ for every $k$, whereas
$D_k>\alpha$ for all sufficiently large $k$.
\end{proof}

\begin{proposition}\label{prop:interval-neg}
Let $\Omega=(0,\ell)$ and $\beta=\alpha/(2\ell)$, with $\alpha<0$. Then
$\Omega$ has at most two negative Robin eigenvalues, and for every
$k\ge2$,
\[
\lambda_k(\Omega,\beta)\ell^2\ \to\ \pi^2(k-1)^2
\qquad\text{as }\alpha\to-\infty .
\]
Consequently, for every $c>0$ and every $k\ge2$, the inequality
$\lambda_k(\Omega,\beta)\ell^2\le\pi^2k^2+c\alpha$ fails for all
sufficiently negative $\alpha$: no such bound with a positive coefficient of $\alpha$ holds in dimension one for negative parameters.
\end{proposition}
\begin{proof}
Scale $\ell=1$, so that $\beta=\alpha/2<0$, and put $B=|\beta|$. A negative eigenvalue
$-\kappa^2$ has an even or odd eigenfunction, $\cosh(\kappa(x-\frac12))$ or
$\sinh(\kappa(x-\frac12))$, and the boundary conditions give
$\kappa\tanh(\kappa/2)=B$, respectively $\kappa\coth(\kappa/2)=B$. The
first equation has exactly one positive solution; the second has one if
$B>2$ and none otherwise, since $\kappa\coth(\kappa/2)$ increases from
$2$ to $\infty$. This proves the first claim. For $B>2$ the positive
eigenvalues are $q_m^2$, where $q_m$ satisfies the boundary equation
$q_m+2\arctan(B/q_m)=m\pi$. Since its left-hand side is strictly
increasing from $\pi$ to infinity for $B>2$, there is precisely one root
$q_m\in((m-1)\pi,m\pi)$ for each $m\ge2$. The two negative eigenvalues
are $\lambda_0,\lambda_1$. Hence
$\lambda_k=q_k^2$ for $k\ge2$, with $(k-1)\pi<q_k<k\pi$ bounded, so that $2\arctan(B/q_k)\to\pi$ and $q_k\to(k-1)\pi$ as
$B\to\infty$. Thus $\lambda_k-\pi^2k^2\to-\pi^2(2k-1)$ stays
bounded, while $c\alpha\to-\infty$.
\end{proof}

\section{A product principle}\label{sec:product-principle}
We use the Robin Riesz mean bound to pass from one factor to the product.

\begin{theorem}\label{thm:general-product}
Let $\Omega_1\subset\mathbb{R}^{d_1}$ and $\Omega_2\subset\mathbb{R}^{d_2}$
be bounded Lipschitz domains, where $d_1\ge2$ and $d_2\ge1$.
Suppose that, for some $\beta\in\mathbb{R}$,
\begin{equation}\label{eq:factor-hypothesis}
\mathcal{N}_{\Omega_1}(t;\beta)
\ge C_{d_1}|\Omega_1|
\left(t-\beta\frac{|\partial\Omega_1|}{|\Omega_1|}\right)_+^{d_1/2}
\end{equation}
for every $t\in\mathbb{R}$. Then $\Omega=\Omega_1\times\Omega_2$
satisfies
\begin{equation}\label{eq:general-product-count}
\mathcal{N}_\Omega(\Lambda;\beta)
\ge C_{d_1+d_2}|\Omega|
\left(\Lambda-\beta\frac{|\partial\Omega|}{|\Omega|}\right)_+^{(d_1+d_2)/2}
\end{equation}
for every $\Lambda\in\mathbb{R}$.
In particular, if $\Omega_1$ satisfies the Robin P\'olya inequalities~\eqref{eq:conj-beta} for all Robin parameters of a given
sign, so does $\Omega_1\times\Omega_2$.
\end{theorem}

\begin{proof}
Put $g_1=\beta|\partial\Omega_1|/|\Omega_1|$ and $g_2=\beta|\partial\Omega_2|/|\Omega_2|$,
and write $\lambda_j=\lambda_j(\Omega_2,\beta)$.
By separation of variables, the product eigenvalues are
$\lambda_i(\Omega_1,\beta)+\lambda_j(\Omega_2,\beta)$, $i,j\in\mathbb{N}_0$. Moreover,
\[
|\Omega|=|\Omega_1||\Omega_2|,
\qquad
g_1+g_2=\beta\frac{|\partial\Omega|}{|\Omega|}.
\]
Summing \eqref{eq:factor-hypothesis} over the spectrum of
$\Omega_2$ and applying Proposition~\ref{prop:RieszGamma}
with $\gamma=d_1/2\ge1$, we obtain
\begin{align*}
\mathcal{N}_\Omega(\Lambda;\beta)
&=\sum_{j=0}^\infty\mathcal{N}_{\Omega_1}(\Lambda-\lambda_j;\beta)\\
&\ge C_{d_1}|\Omega_1|
\sum_{j=0}^\infty(\Lambda-g_1-\lambda_j)_+^{d_1/2}\\
&\ge C_{d_1}L_{d_1/2,d_2}^{\cl}
|\Omega_1||\Omega_2|
(\Lambda-g_1-g_2)_+^{(d_1+d_2)/2}.
\end{align*}
Since
$C_{d_1}L_{d_1/2,d_2}^{\cl}=C_{d_1+d_2}$,
this proves \eqref{eq:general-product-count}.
The eigenvalue formulation follows from the counting
formulation and the normalisation~\eqref{eq:betan}.
For $\beta<0$, the hypothesis
\eqref{eq:factor-hypothesis} is needed also for
negative $t$, since $g_1<0$.
\end{proof}

\begin{remark}\label{rem:products-cylinders}
In view of Remark~\ref{rem:disk-rect}, the product principle extends the
Robin P\'olya inequalities to cuboids of any dimension $d\ge3$ and to
products of a disk with any bounded Lipschitz domain, including circular
cylinders; see~\cite{LPVsupp}. The condition $d_1\ge2$ in Theorem~\ref{thm:general-product}
is needed only to apply Proposition~\ref{prop:RieszGamma} with
$\gamma=d_1/2\ge1$.
\end{remark}

\section{Low eigenvalues  on simply connected planar domains}\label{sec:low}

In this section we prove Theorem~\ref{thm:low}. Throughout, $\mathbb{D}$ is the
unit disk, $J_m$ are the Bessel functions, and $j:=j_{0,1}$, so that
$\mathcal{J}=\pi(j^2-2)$.

\subsection{Trial functions on the disk}\label{sec:low-trial}

\begin{lemma}\label{lem:profile}
Let
\[
v\left(r\er^{\ir\theta}\right):=g(r)\er^{\ir\theta},\qquad
g(r):=\frac{J_1(jr)}{J_1(j)},\qquad 0\le r\le1.
\]
Then the following statements hold.
\begin{enumerate}[label=\textup{(\roman*)}]
\item $-\Delta v=j^2v$ in $\mathbb{D}$, and $\partial_n v+v=0$, $|v|=1$ on
$\partial \mathbb{D}$.
\item $\displaystyle\int_{\mathbb{D}}|v|^2\,\dr x=\pi$ and
$\displaystyle\int_{\mathbb{D}}|\nabla v|^2\,\dr x=\mathcal{J}$, where
$2\pi<\mathcal{J}<4\pi$.
\item If $f:\mathbb{D}\to\mathbb{C}$ is a conformal map onto a bounded domain, then
\begin{equation}\label{eq:area}
\int_{\mathbb{D}} |v|^2|f'|^2\,\dr x\ge\int_{\mathbb{D}}|f'|^2\,\dr x.
\end{equation}
\end{enumerate}
\end{lemma}

\begin{proof}
(i) The equation holds since $g(r)$ is a multiple of $J_1(jr)$. By the
Bessel recurrence $sJ_1'(s)+J_1(s)=sJ_0(s)$, we have
$g'(1)+g(1)=jJ_0(j)/J_1(j)=0$, and $g(1)=1$.

(ii) The Bessel integral identity gives
\[
\int_{\mathbb{D}}|v|^2\,\dr x=\frac{\pi}{J_1(j)^2}
\left(J_1(j)^2-J_0(j)J_2(j)\right)=\pi.
\]
Integrating by parts and using~(i), we obtain
$\int_{\mathbb{D}}|\nabla v|^2\,\dr x
=j^2\int_{\mathbb{D}}|v|^2\,\dr x-\int_{\partial \mathbb{D}}|v|^2\,\dr s=\mathcal{J}$.
Also, $\mathcal{J}>2\pi$, since the harmonic extension $z\mapsto z$ of
the boundary values of $v$ has energy $2\pi$ and $v$ is not harmonic. The
inequality $\mathcal{J}<4\pi$ is equivalent to $j<\sqrt6$, which follows
from $J_0(\sqrt6)<0$: the alternating series for $J_0(\sqrt6)$, truncated
after the term of degree eight, gives the upper bound
\[
J_0\left(\sqrt6\right)<1-\frac32+\frac9{16}-\frac3{32}+\frac9{1024}
=-\frac{23}{1024}.
\]

(iii) The radial function $g$ is positive on $(0,1]$, increases to its
unique maximum and then decreases to $g(1)=1$;
see~\cite[Proposition~4]{FreitasLaugesenSzego}. Thus, $g^2-1$ changes
sign exactly once in $(0,1)$, from negative to positive, at some radius
$r_0$, and $\int_0^1(g^2-1)r\,\dr r=0$ by~(ii). The circular mean
$M(r)$ of $|f'|^2$ is nondecreasing in $r$, by subharmonicity. Hence
\[
\int_{\mathbb{D}}\left(|v|^2-1\right)|f'|^2\,\dr x
=2\pi\int_0^1\left(g(r)^2-1\right)\left(M(r)-M(r_0)\right)r\,\dr r\ge0,
\]
which is~\eqref{eq:area}.
\end{proof}

By Lemma~\ref{lem:profile}(i) and~\cite[Proposition~4]{FreitasLaugesenSzego},
we have $\lambda_1(\mathbb{D},1)=j^2$, with the eigenfunctions $\operatorname{Re}v$
and $\operatorname{Im}v$. Moreover, the constant function and
$\operatorname{Re}v$ are orthogonal in $L^2(\mathbb{D})$ and with respect to the
Robin form $q_\beta$ on $\mathbb{D}$ for every $\beta\in\mathbb{R}$, and their
Rayleigh quotients are $2\beta$ and $(\mathcal{J}+2\pi\beta)/\pi$,
respectively, by Lemma~\ref{lem:profile}(ii). Since $\mathcal{J}>0$, the
min--max principle gives
$\pi\lambda_1(\mathbb{D},\beta)\le\mathcal{J}+2\pi\beta$, that is,
\[
F(t)\le\mathcal{J}+t\qquad\text{for all }t\in\mathbb{R},
\]
in the notation of Remark~\ref{rem:earlier-robin}, with equality at
$t=2\pi$.

\subsection{Proof of Theorem~\ref{thm:low}}\label{sec:low-proof}

Let $\beta_\Omega=\alpha/|\partial\Omega|$, and choose real
$L^2(\Omega)$-orthonormal Robin eigenfunctions $u_0,u_1$ corresponding to
$\lambda_0(\Omega,\beta_\Omega)$ and $\lambda_1(\Omega,\beta_\Omega)$, with
$u_0>0$. We use either $w=v$ or $w(z)=z$ as a trial function on the disk.
For $k=1$, by~\cite[Lemma~5]{FreitasLaugesenSzego} there exists a
conformal map $\Phi:\Omega\to \mathbb{D}$ such that the real and imaginary parts of
$W:=w\circ\Phi$ are orthogonal to $u_0$ in $L^2(\Omega)$. For $k=2$, the
construction in~\cite[\S\S 3--4]{KimLaugesen} gives a map $\Phi$ such that
the real and imaginary parts of $W:=w\circ\Phi$ are orthogonal to both
$u_0$ and $u_1$. The proofs of these orthogonalisation results apply to
either choice of $w$: they use continuity, equivariance under reflections
and a positive boundary value of the radial part, independently of the
Robin parameter.
The map $\Phi$ is either a conformal bijection or the composition of a
conformal map onto $\mathbb{D}$, a fold onto a hyperbolic cap, and a conformal map
from the cap onto $\mathbb{D}$. In the latter case the fold is a reflection on one
of the two parts of the disk and the identity on the other.

The function $W$ is bounded, extends continuously to $\overline\Omega$,
and is smooth in $\Omega$ except possibly along the preimage of the arc
across which the disk is folded. By conformal invariance of the Dirichlet integral,
\[
\int_\Omega|\nabla W|^2\,\dr x\le k\int_{\mathbb{D}}|\nabla w|^2\,\dr x.
\]
Since $W$ is continuous across the arc, $W\in H^1(\Omega;\mathbb{C})$.
Moreover, $|W|=1$ on $\partial\Omega$, so that
$\beta_\Omega\int_{\partial\Omega}|W|^2\,\dr s=\alpha$. Applying the
variational inequality
$\lambda_k(\Omega,\beta_\Omega)\int_\Omega|u|^2\,\dr x
\le q_{\beta_\Omega}[u]$ to the real and imaginary parts of $W$ and adding,
we obtain
\begin{equation}\label{eq:rayleigh}
\lambda_k(\Omega,\beta_\Omega)\int_\Omega|W|^2\,\dr x
\le k\int_{\mathbb{D}}|\nabla w|^2\,\dr x+\alpha.
\end{equation}

Suppose first that $\lambda_k(\Omega,\beta_\Omega)\ge0$, and take $w=v$.
On each of the (at most $k$) parts $\Omega_i$ of $\Omega$ mapped onto $\mathbb{D}$
by $\Phi$, let $f:\mathbb{D}\to\Omega_i$ be the inverse of the restriction of
$\Phi$, precomposed with complex conjugation if necessary to make $f$
holomorphic. Since $|v(\overline z)|=|v(z)|$,
applying~\eqref{eq:area} on each part and adding gives
$\int_\Omega|W|^2\,\dr x\ge|\Omega|$. Inserting this
into~\eqref{eq:rayleigh} and using Lemma~\ref{lem:profile}(ii)
proves~\eqref{eq:low}.

Suppose now that $\lambda_k(\Omega,\beta_\Omega)<0$, and take $w(z)=z$.
Then $\int_{\mathbb{D}}|\nabla w|^2\,\dr x=2\pi$ and $|W|\le1$, so that
$\int_\Omega|W|^2\,\dr x\le|\Omega|$ and~\eqref{eq:rayleigh} implies
\begin{equation}\label{eq:low-neg}
|\Omega|\lambda_k(\Omega,\beta_\Omega)\le 2\pi k+\alpha<k\mathcal{J}+\alpha,
\end{equation}
since $\mathcal{J}>2\pi$. The first inequality in~\eqref{eq:low-neg}
also holds when $\lambda_k(\Omega,\beta_\Omega)=0$, by continuity in $\alpha$.
This proves the bound~\eqref{eq:low} for all $\alpha\in\mathbb{R}$.

Finally, we prove optimality. Since $\lambda_1(\mathbb{D},1)=j^2$, equality
in~\eqref{eq:low} holds for $k=1$, $\Omega=\mathbb{D}$ and $\alpha=2\pi$. For
$k=2$, let $\Omega_\varepsilon$ be the union of two unit disks with centres at
$\pm(1-\varepsilon)$, and let $\varepsilon\downarrow0$. By the sharpness
assertion in~\cite[Theorem~1.1]{KimLaugesen}, at $\alpha=4\pi$ the
normalised eigenvalue
$|\Omega_\varepsilon|\lambda_2(\Omega_\varepsilon,4\pi/|\partial\Omega_\varepsilon|)$
tends to $2\pi\lambda_1(\mathbb{D},1)=2\pi j^2=2\mathcal{J}+4\pi$. This completes
the proof of Theorem~\ref{thm:low}.

\section*{\phantomsection Acknowledgements}
\addcontentsline{toc}{section}{Acknowledgements}
The work of ML and IP was partially supported by the AI for Math Fund, an initiative by Renaissance Philanthropy funded by XTX Markets.
Research of IP was also partially supported by NSERC and FRQNT. 
The work of DV was supported by the NSERC Canada Graduate Research Scholarship -- Doctoral.

\section*{\phantomsection AI usage statement}
\addcontentsline{toc}{section}{AI usage statement}
We used ChatGPT Astra 6.2 and 6.3, Claude Fable 5.2, and Gemini 4 Neon  for mathematical exploration and editorial purposes throughout this project. Many of the arguments in this paper emerged from discussions with LLMs. Moreover, they helped develop both the analytic proofs and the computer-assisted verifications in the supplement, with code written by Claude and ChatGPT. All mathematical arguments were independently checked and reworked by the authors.

\section*{\phantomsection Data availability statement}
\addcontentsline{toc}{section}{Data availability statement}

The accompanying supplement \cite{LPVsupp} and scripts are available for download at \url{https://michaellevitin.net/robin.html} and \url{https://github.com/michaellevitin/robin}.

\end{document}